\documentclass[11pt]{article}
\usepackage[a4paper,textwidth=6.75in,textheight=9.95in,centering,headheight=14pt]{geometry}
\usepackage{amsmath,amsthm,amssymb,mathtools,xcolor}
\definecolor{ink}{RGB}{16,64,85}
\usepackage[colorlinks=true,allcolors=ink]{hyperref}
\hypersetup{pdftitle={Planar Kakeya averages and the distribution of midpoints},
 pdfsubject={Harmonic analysis and geometric measure theory}}
\numberwithin{equation}{section}
\newtheorem{thm}{Theorem}[section]
\newtheorem{lem}[thm]{Lemma}
\newtheorem{cor}[thm]{Corollary}
\newtheorem{prop}[thm]{Proposition}
\theoremstyle{remark}
\newtheorem{rem}[thm]{Remark}
\newtheorem{ex}[thm]{Example}
\newcommand{\R}{\mathbb R}
\newcommand{\ind}{\mathbf{1}}
\newcommand{\A}{\mathcal A}
\newcommand{\K}{\mathcal K}
\newcommand{\eps}{\varepsilon}
\newcommand{\dd}{\,d}
\newcommand{\arxiv}[1]{\href{https://arxiv.org/abs/#1}{arXiv:#1}}
\newcommand{\doiref}[1]{\href{https://doi.org/#1}{doi:#1}}
\newcommand{\ang}{\Theta}

\newcommand{\cM}{\mathcal M}
\newcommand{\ba}{\vec a}
\title{Planar Kakeya averages and the distribution of midpoints}
\author{Hanlin Liu, Yilun Chen, and Aoqi Zhang}
\date{}
\hypersetup{pdfauthor={Hanlin Liu, Yilun Chen, Aoqi Zhang}}
\newcommand{\papertitle}{%
  \begin{center}
   {\LARGE\bfseries Planar Kakeya averages and the\\[3pt] distribution of midpoints\par}
   \vspace{1em}
   {\small\MakeUppercase{Hanlin Liu, Yilun Chen, and Aoqi Zhang}\par}
  \end{center}%
}
\DeclareMathSizes{10}{10}{8}{6}
\begin{document}
\fontsize{10}{11.7}\selectfont
\setlength{\abovedisplayskip}{5.5pt plus 2pt minus 2pt}
\setlength{\belowdisplayskip}{5.5pt plus 2pt minus 2pt}
\pagestyle{myheadings}
\markright{\textcolor{ink}{\small\sffamily Planar Kakeya averages and the distribution of midpoints}}
\thispagestyle{plain}
\papertitle

\begin{abstract}
Choose a unit segment in every unoriented direction in the plane.
If the distinct midpoints serve prescribed fractions
$p_1\ge p_2\ge\cdots$ of the directions, the infimum of the area
is comparable to $\sum_i p_i/(1+\log i)$. One configuration is
optimal up to constants at every small neighbourhood scale, with the
midpoints fixed at the centres of consecutive intervals of
lengths $p_i$ on a unit segment. The construction uses a planar
set with two uniform marginals and optimal Favard length decay.
When the angular intervals themselves are specified, a capacity
measures the cost of their arrangement. We determine the
worst norm of weighted maximal averages over outer parts of the
segments, uniformly for
$1\le r<\infty$. The main estimate uses quantiles of line
intercepts to control mixed moments. For midpoints restricted
to a fixed subset of a line we characterize the area infimum by
the depth of a separated binary tree. On a finite tree of height
$n$ an exponential upper bound on the largest prescribed frequency
suffices for area of order $1/(n+1)$. For any compactly supported
law on a line the infimum of the area depends only on the atoms.
Every atomless law is attained by a compact null set. Under
a Frostman upper bound of any positive exponent we obtain
the optimal neighbourhood estimate at all scales.
\end{abstract}

\section{Introduction}\label{sec:intro}

Unit segments with a common midpoint sweep out a disk of area
$\pi/4$ as the direction varies. With a free choice of midpoint
they can fit in a compact set of area zero. What happens if we
prescribe how often each midpoint is used? For $N$ midpoints,
does a fraction proportional to $1/i$ at the $i$-th point cost
the same area as a fraction $1/N$ at every point?

We approach this question through a maximal operator with a
separate coefficient at each midpoint. Choosing the coefficients
independently of the frequencies lets us test many different
ranks in a single estimate.

\subsection{Prescribed frequencies}

Write $\ang=[-\pi/2,\pi/2)$ for the unoriented directions with
probability measure $\dd\theta/\pi$. Set
\[
 v_\theta=(\cos\theta,\sin\theta),\qquad
 I(a,v)=\{a+tv:-1/2\le t\le1/2\}.
\]
For $K\subset\R^2$ put
$K_\delta=\{z:\operatorname{dist}(z,K)\le\delta\}$, so that $K_0=K$
for closed $K$. Write $|\cdot|$ for Lebesgue measure, in the
dimension indicated by the argument. Logarithms are natural unless
otherwise specified.

Let $p$ be a finite or countably infinite list of positive numbers
$p_1\ge p_2\ge\cdots$ with $\sum_i p_i=1$. A realization consists
of a compact $K\subset\R^2$, distinct points $a_i$ and a measurable
partition $(E_i)$ of $\ang$ satisfying
\begin{equation}\label{assignment}
 |E_i|=\pi p_i,\qquad I(a_i,v_\theta)\subset K\quad(\theta\in E_i).
\end{equation}
Thus $p$ records a choice of segments. Other segments in $K$
have no effect on the assignment, even if more than one midpoint
is admissible in a given direction.

Let $m_\delta(p)$ be the infimum of $|K_\delta|$ over realizations.
Define
\begin{equation}\label{cost}
 R(p)=\sum_i\frac{p_i}{1+\log i},\qquad
 D(\delta)=
 \begin{cases}
  (1+\log(1/\delta))^{-1},&0<\delta\le1/2,\\
  0,&\delta=0.
 \end{cases}
\end{equation}
We use $X\lesssim Y$ to mean $X\le CY$ with an absolute constant
and $X\asymp Y$ when both comparisons hold. A subscript allows the
constant to depend on the indicated parameter.

\begin{thm}[Prescribed frequencies]\label{main}
For each $p$ there is one realization with set $K(p)$ such that,
simultaneously for $0\le\delta\le1/2$,
\begin{equation}\label{mainineq}
 R(p)+D(\delta)\ \lesssim\ m_\delta(p)
 \ \le\ |K(p)_\delta|\ \lesssim\ R(p)+D(\delta).
\end{equation}
One can prescribe $a_i=(0,t_i-1/2)$, where
$t_i=\sum_{j<i}p_j+p_i/2$. More generally, the upper bound
holds for distinct $a_i=(0,w_i)$ satisfying
\begin{equation}\label{positions}
 |w_i-\varphi(t_i)|\le A p_i,\qquad
 A^{-1}(v-u)\le\varphi(v)-\varphi(u)\le A(v-u)
\end{equation}
for $0\le u<v\le1$, with a constant depending only on $A\ge1$.

Alternatively, if the positions are free, one can take distinct
midpoints in $\{0\}\times[-1,1]$ and assign
\begin{equation}\label{ordered}
 E_i=[\theta_{i-1},\theta_i),\qquad
 \theta_0=-\pi/2,\qquad
 \theta_i=-\pi/2+\pi\sum_{j\le i}p_j .
\end{equation}
\end{thm}

For equal masses on $N$ points the area has order $1/\log(2+N)$.
For the harmonic masses in the opening question it has order
$\log\log N/\log N$ as $N\to\infty$. Section~\ref{sec:profiles} explains why testing only one
initial part of the list at a time misses the extra factor.

For prescribed angular intervals in arbitrary order,
Theorem~\ref{capthm} gives a capacity formula. Its kernel is
the reciprocal of the sum of two interval lengths and the
distance between their centres. Spreading the longer intervals
evenly around the circle can increase the optimal area by an
unbounded factor over $R(p)$, as in Example~\ref{reorder}.

For $A\subset\R^2$ let $\K(A)$ consist of the compact sets containing
at least one unit segment in every direction with midpoint in $A$.
Let $P_N$ be the $N$ equally spaced points of
$\{0\}\times[-1/2,1/2]$ including the endpoints if $N\ge2$, and
$P_1=\{(0,0)\}$.

\begin{thm}[Finite midpoint sets]\label{finite}
For every $N\ge1$ there is a single $K^{(N)}\in\K(P_N)$ such that
for $0\le\delta\le1/2$, with $0^{-1}=+\infty$,
\begin{equation}\label{finiteineq}
 \inf_{1\le\#A\le N}\ \inf_{K\in\K(A)} |K_\delta|
 \ \asymp\ |(K^{(N)})_\delta|
 \ \asymp\ \frac{1}{\log(2+\min\{N,\delta^{-1}\})}.
\end{equation}
The realization uses each point of $P_N$ on exactly $1/N$ of the directions.
\end{thm}

The lower bounds allow arbitrary positions. The two constructions
in Theorem~\ref{main} need separate statements. If $w_i$ increase
and we also impose \eqref{ordered}, the chosen half-segments in
$x>0$ from different labels are disjoint, since $w_i+x\tan\theta$
increases across the labels. Their total area is $\pi/8$.

\subsection{A uniform norm formula}

Use normalized arclength $\sigma$ on the full circle $S^1$.
For points $\ba=(a_i)$ in $\R^2$ and coefficients
$c_1\ge c_2\ge\cdots\ge0$, with the same finite or countable
index set, put
\begin{equation}\label{annular}
 T_a f(v)=\int_{1/4}^{1/2}|f(a+tv)|\dd t,\qquad
 \cM_{\ba,c}f(v)=\sup_i c_i T_{a_i} f(v) .
\end{equation}
Terms with $c_i=0$ can be omitted. By polar coordinates each
integral is well defined almost everywhere on $L^r(\R^2)$, and a
countable family has a common exceptional set of measure zero.
See Corollary~\ref{full} for integration through the midpoint.

For $1\le r<\infty$ and $x_+=\max\{x,0\}$ define
\begin{equation}\label{profile}
 H_r(N)=\sum_{d=0}^{\lfloor\log_2 N\rfloor}2^{d(2-r)_+},
 \qquad
 \Phi_r(c)=\sup_N
 \left(H_r(N)\,\frac1N\sum_{i\le N}c_i^r\right)^{1/r}.
\end{equation}
Here and below $N$ ranges over positive integers no larger than
the length of the list. We use $\|\cdot\|_{r\to r}$ for norms from
$L^r(\R^2)$ to $L^r(S^1,\sigma)$.

\begin{thm}[Weighted maximal averages]\label{analytic}
Let $\ba^\circ=((0,w_i))$ be any list with $|w_i|\le1/2$
such that for every $N$,
\begin{equation}\label{prefixsep}
 |w_i-w_j|\ge1/(2N)\qquad(1\le i<j\le N).
\end{equation}
Then for every nonincreasing nonnegative list $c$,
\begin{equation}\label{norm}
 \Phi_r(c)\ \lesssim\
 \|\cM_{\ba^\circ,c}\|_{r\to r}
 \ \le\ \sup_{\ba}\|\cM_{\ba,c}\|_{r\to r}
 \ \lesssim\ \Phi_r(c),\qquad 1\le r<\infty .
\end{equation}
The supremum is over all placements in the plane. All comparison
constants are independent of $r$, the coefficients and the length
of the list. Infinite values are allowed.
\end{thm}

For example, start at $-1/2$ and successively insert the
midpoints of all dyadic intervals of $[-1/2,1/2]$ in order of
increasing generation, from left to right. The first $N$ points belong to the grid of mesh
$2^{-\lceil\log_2N\rceil}$ and satisfy \eqref{prefixsep}.

For fixed $r$, \eqref{profile} simplifies to
\begin{equation}\label{fixedforms}
 \Phi_r(c)\asymp_r
 \begin{cases}
 \sum_i c_i,&r=1,\\
 \sup_i i^{2/r-1}c_i,&1<r<2,\\
 \sup_i (1+\log i)^{1/r}c_i,&2\le r<\infty .
 \end{cases}
\end{equation}
Indeed, the average of the first $N$ powers dominates $c_N^r$.
For $1<r<2$ use $H_r(N)\asymp_r N^{2-r}$ and
$\sum_{i\le N} i^{r-2}\lesssim_r N^{r-1}$ for the reverse
comparison. For $r\ge2$ split the sum of $1/(1+\log i)$ at
$\sqrt N$. For $r=1$ simply use $H_1(N)\asymp N$.

For unit coefficients on $N$ points, write $\A_A=\sup_{a\in A}T_a$.
The uniform formula gives
\begin{equation}\label{plain}
 \|\A_{P_N}\|_{r\to r}
 \asymp\sup_{1\le\#A\le N}\|\A_A\|_{r\to r}
 \asymp H_r(N)^{1/r}.
\end{equation}
For the lower bound on $P_N$ only separation at the final value
$N$ is used, as seen in Section~\ref{sec:grid}. For $1\le r<2$
the geometric sum is comparable, with absolute constants, to
\[
 N^{2-r}\min\{1+\log N,(2-r)^{-1}\}.
\]
The sum thus captures the transition at $r=2$ even when $r$
varies with $N$.

The endpoint used in the area problem takes a particularly simple
form. For arbitrary $\lambda_i>0$ with $\sum_i\lambda_i\le1$,
\begin{equation}\label{weighted}
 \left\|\sup_i
 \frac{T_{a_i}f}{\sqrt{1+\log(1/\lambda_i)}}\right\|_2
 \lesssim\|f\|_2 .
\end{equation}
We prove this directly. Taking $\lambda_i=1/(2i^2)$ and testing on
$\ind_K$ gives the rank sum $R(p)$. Choosing $\lambda_i=p_i$ can
give a strictly weaker bound in order of magnitude.

\subsection{A fixed set on a line}

For a nonempty $W\subset\R$ put $A_W=\{0\}\times W$ and
$m_W(\delta)=\inf_{K\in\K(A_W)}|K_\delta|$. We quantify how
often one can split a subset of $W$ into two well separated
parts. The sizes and locations of the gaps may vary from node
to node.

Consider a full binary tree of height $n$, with all its $2^n$
leaves at level $n$ labelled by distinct points of $W$. Write
$W_v$ for the labels below a node $v$ and $D_v=\operatorname{diam} W_v$.
Require the root diameter to be at most one and, at every split,
\begin{equation}\label{sparse}
 \operatorname{dist}(W_{v0},W_{v1})
 \ge 8\max\{D_{v0},D_{v1},\delta\}.
\end{equation}
Let $d_\delta(W)$ be the supremum of the possible heights. A
single leaf gives height zero. The root restriction localizes
the definition to the length scale of the segments.

For coefficients $c(w)\ge0$ on $W$ put
\[
 \mathcal B_r(W,c)=
 \sup_{F\subset W}\left\|\sup_{w\in F}c(w)T_{(0,w)}\right\|_{r\to r},
\]
where the supremum is over nonempty finite subsets. For countable
$W$ this is the usual operator norm by monotone convergence.

\begin{thm}[Collinear midpoints]\label{fixed}
For any nonempty $W\subset\R$,
\begin{align}
 m_W(\delta)&\asymp (1+d_\delta(W))^{-1}
                 &&(0\le\delta\le1/2),\label{treearea}\\
 \mathcal B_r(W,c)&\asymp
   \sup_{F\subset W}(1+d_0(F))^{1/r}\min_{w\in F} c(w)
                 &&(2\le r<\infty).\label{treenorm}
\end{align}
Again $F$ ranges over nonempty finite sets. The constants are
absolute, with $1/(1+\infty)=0$.
\end{thm}

For $c=1$ the right side of \eqref{treenorm} is
$(1+d_0(W))^{1/r}$. If $W$ is enumerated in decreasing order
of the coefficients it suffices to take the initial segments.
Indeed replacing $F$ by the prefix through its last index
preserves the minimum and can only increase the depth.

For $W=\{0\}\cup\{1/j:j\ge1\}$ the zero-scale infimum is zero
and is never attained. Replacing $1/j$ by $2^{-j}$ gives a positive
infimum. The configurations in \eqref{treearea} may depend on
$\delta$, as is necessary in the first example.

For exact frequencies we can also use trees whose leaves have
different depths. At every internal node there are two children.
The height $n$ is the maximum leaf depth. Keep the root diameter
bound and label the leaves by distinct heights as before.

\begin{thm}[Prescribed masses on a tree]\label{balanced}
Suppose \eqref{sparse} holds at $\delta=0$ and the leaves have
positive masses of sum one satisfying
\[
                       \max_i p_i\le 2^{-\alpha n},\qquad 0<\alpha\le1.
\]
There is one realization of these masses at the given midpoints with
\begin{equation}\label{treeprescribed}
 |K_\delta|\asymp_\alpha (1+n)^{-1}
\end{equation}
for every $0\le\delta\le1/2$ for which \eqref{sparse} holds.
\end{thm}

On a tree with all leaves at depth $n$, split proportions in
$[\eps,1-\eps]$ suffice by taking $\alpha=-\log_2(1-\eps)$.
The theorem allows proportions arbitrarily close to zero or one.
For example, on such a tree with $n\ge2$, split the mass arbitrarily
at the root and equally below it. Then $\alpha=1/2$ works uniformly.
In particular the upper area bound in Theorem~\ref{fixed} can
be realized up to constants with equal masses on the leaves of
a deepest finite tree when the depth is finite. The assignments
in Theorem~\ref{balanced} may use several angular intervals per
midpoint.

\subsection{General laws on a line}
Let $\mu$ be a compactly supported probability measure on $\R$.
Write $M(\mu)$ for the least area, in the sense of an infimum,
of a compact $K$ admitting a Borel map $b:\ang\to\operatorname{supp}\mu$
such that
\[
 b_\#(\dd\theta/\pi)=\mu,\qquad
 I((0,b(\theta)),v_\theta)\subset K\quad(\theta\in\ang).
\]
For a finite subset $F$ of its atoms let $M_F$ be the analogous
infimum requiring only disjoint Borel direction sets of normalized
lengths $\mu\{w\}$ at heights $w\in F$. The remaining directions
are free of any requirement. Write $\mu_{\rm at}$ for the atomic part.

\begin{thm}[Atomic reduction]\label{laws}
For every such $F$, including the empty set,
\begin{equation}\label{lawcost}
 0\le M(\mu)-M_F\le \frac{\pi}{4}\,\mu_{\rm at}(\R\setminus F).
\end{equation}
There is a compact null realization if and only if $\mu$ is atomless.
In that case $b$ can be chosen one-to-one off a null set.
\end{thm}

In particular, a single atom of mass $t$ costs exactly $\pi t/4$,
regardless of the distribution of the remaining atomless mass.
The assertion concerns area at scale zero.

Upper growth alone at a positive power gives a quantitative
version. The lower bound for neighbourhoods then has exactly
the order of the classical unrestricted bound.

\begin{thm}[One realization at all scales]\label{reglaw}
Let $0<\beta\le1$, $A\ge1$, and suppose $\operatorname{diam}(\operatorname{supp}\mu)\le A$
and that for every interval $J$,
\begin{equation}\label{frost}
             \mu(J)\le A|J|^\beta .
\end{equation}
There is a realization of the exact law by a single compact set
$K$ with
\begin{equation}\label{lawall}
            |K_\delta|\asymp_{A,\beta}D(\delta)
                         \qquad(0\le\delta\le1/2).
\end{equation}
\end{thm}

There is no lower mass assumption. The main issue is that two intervals of equal probability can have
very different lengths. In Section~\ref{sec:laws} we choose
which binary digits of the slope determine the next digits of
the height quantile, using the actual range of heights still
available. The order can depend on earlier choices, while each
completed stage gives a bijection of words.

For example, fix $0<\beta<1$ and a $\beta$-Frostman probability
on the middle half of $[0,1]$ supported by a null set, such as
the natural measure on a two-branch Cantor set of contraction
$2^{-1/\beta}$. At each depth $j\ge0$ put an affine copy of the
probability in every dyadic interval of that depth, with equal
weights of sum one. Mix the resulting laws with weights
proportional to $2^{-j^2}$. The mixture is singular and has full
support. Each level satisfies \eqref{frost} uniformly, by counting
the intervals met when $|J|\ge2^{-j}$ and using
$2^{-j}(2^j|J|)^\beta\le |J|^\beta$ otherwise. Yet
$\mu([0,2^{-n}])$ decays faster than every power of $2^{-n}$,
since levels $j<n-2$ make no contribution.

Without \eqref{frost} the decay can be much slower. In
Corollary~\ref{cor:freebits}, for a law specified by freely
choosing certain binary digits, the optimal area at scale
$2^{-n}$ is comparable to the reciprocal of one plus the number
of free digits among the first $n$.
\subsection{Related work}

Fraser, Olson and Robinson \cite[Section~5]{FOR} encode families of
segments by maps from unoriented directions to their centres.
Fraser and Yang \cite[Definitions~2.1 and~2.2 in the preprint]{FY}
formulate the restricted Kakeya problem for a given set of midpoints
and define a maximal function using averages over tubes. Their
dimension estimates measure the size of the allowed set through
fractal dimensions. All nonempty finite sets have box dimension zero,
so such a parameter alone does not distinguish the different
values of $N$. In \eqref{annular} both the zero transverse width
and the fixed positive distance to the centre enter the proof.

Chen et al.\ \cite[Theorem~1.1]{Chen} prove that every uncountable
Borel set of allowed midpoints in $\R^d$, $d\ge2$, admits a compact
restricted Kakeya set of Lebesgue measure zero. For countably many
points, the admissible directions for some point must have positive
measure, hence the union has positive area in the plane. For $N$
points this argument gives $\pi/(4N)$ by polar coordinates. We seek
a bound uniform in the geometry of those points, and, more precisely,
one sensitive to the full distribution of the choice. In
Theorem~\ref{laws} we prescribe the entire law on a line.
Cs\"ornyei and Suomala \cite[Theorem~1.1 and Section~2]{CS}
characterize single projections of length measure on purely
unrectifiable sets and use separated squares. We need a compact
set carrying a graph over the whole direction interval with
both marginal laws prescribed. We permute intervals of unequal
length and obtain separation outside a summable exceptional set.

For unrestricted planar Kakeya sets the optimal order of the area
of a $\delta$-neighbourhood is classical. See C\'ordoba
\cite{Cordoba} for the maximal function method, Keich
\cite[Lemma~1.1 and Sections~2--3]{Keich} for the construction, and
Babichenko et al.\ \cite[Theorem~1.4 and Proposition~1.5]{BP}
for the triangle model and an elementary lower bound. We also
use their Cauchy process construction in Theorem~\ref{capthm}. Related
all-scale constructions in arbitrary dimension appear in
\cite{FD,Altaf}. For prescribed positions our auxiliary
construction needs a uniform distribution of intercepts.
Recursive permutations are used in the projection arguments
of Chang, Shmerkin and Suomala \cite{CSS} and Hu, Shi and Zhou
\cite{HSZ}. We use a path estimate for groups of dependent
edges and change the relative scales of two digit expansions
to treat projections near the axes.

For $N$ angular intervals the closure $U$ of the chosen segments
is a union of $N$ double sectors with bounded boundary length
per sector. Hence $|U_\eta|\le |U|+CN\eta$ for $\eta\le1/2$.
Taking $\eta=N^{-2}$ for large $N$ in the classical lower bound
already gives $|U|\gtrsim1/\log(2+N)$. This argument counts
intervals. A single midpoint in \eqref{assignment} may serve
arbitrarily many components, and even for intervals the argument
misses the dependence on $p$.

The usual directional maximal function on the plane has a spatial
output variable and a supremum over directions, as in
\cite{Kim,KLP}. In \eqref{annular} the output is a function of direction.
One can see a relation to a trace problem in the collinear case.
For centres $(0,w_i)$ the lines $y=xs+w_i$ become
\[
 Y=s+w_i X\qquad\text{under}\qquad (X,Y)=(1/x,y/x)
\]
away from $x=0$. At a fixed $s$, all these lines pass through $(0,s)$
in the new coordinates. An ambient planar norm does not by itself
give an estimate on that line of base points. This distinction matters for \eqref{treenorm}.

The tree argument in Section~\ref{sec:fixed} is motivated by the
random maps of Bateman and Katz \cite{BK} and Bateman \cite{Bat}.
Hagelstein, Radillo-Murguia and Stokolos give counterexamples
to pointwise and area bounds for sticky maps without suitable
separation \cite[Section~4]{HRS}, \cite{HRS2}. Kroc, Lee and
Pramanik \cite{KLP} give a corrected characterization for the
ambient directional maximal operator.
Here we impose \eqref{sparse} directly on the midpoint set and
prove both estimates without invoking a tree characterization
for directions. For each tested node we use a dyadic slope
grid. The node and cell then determine all preceding tests.
Separation rules out conflicting outcomes at a given point.

\subsection{Outline of the proof}

In Sections~\ref{sec:cross}--\ref{sec:ranks} we order the lines
by intercept at each slope. The quantiles are Lipschitz graphs
which separate pairs of lines. A key fact is that the probability
intervals of lines through one point have disjoint interiors
even though they come from orders at different slopes. This
gives a mixed moment estimate depending on the size of just one
family. Sections~\ref{sec:circle}--\ref{sec:lower} sum over
coefficient sizes and deduce the area bounds.

Sections~\ref{sec:digits}--\ref{sec:grid} give the projection
construction and the lower bound in \eqref{norm}.
In Section~\ref{sec:prescribed} we group labels until the
cumulative mass doubles and use an energy estimate when the
angular intervals are prescribed.
Section~\ref{sec:profiles} treats examples and translated triangles.
Section~\ref{sec:fixed} proves Theorems~\ref{fixed} and
\ref{balanced} by induction on depth and a random assignment
of heights to slopes. Section~\ref{sec:laws} treats arbitrary
compactly supported laws on a line, including the all-scale
estimate in Theorem~\ref{reglaw}.

\paragraph{Methodology and use of AI.}
The research brief asked how prescribing midpoint frequencies
affects planar Kakeya sets. OpenAI Codex was used extensively to
formulate the results, develop the proofs, search the literature,
prepare the text and check the arguments. In this revision Codex
(GPT-6) proposed the extension to unequal leaf depths, the
permutation argument for arbitrary laws and the choice of digit
positions for Frostman measures. The accompanying Python
scripts test finite examples, including conditional probabilities
and the scheduling of digit permutations. No proof depends on those tests.
\section{Crossings across a Lipschitz graph}\label{sec:cross}

\subsection{A slope chart and its density}

On one chart of $S^1$ write
\[
 v(s)=\frac{(1,s)}{\sqrt{1+s^2}},\qquad -1\le s\le1 .
\]
Consider $m$ points $(u_i,w_i)$ with
$0\le u_i\le1/16$, and set
\[
 b_i(s)=w_i-u_i s,\qquad J=[1/8,1].
\]
A line through the $i$-th point with slope $s$ has equation
$y=xs+b_i(s)$. We allow repeated points so that we can later split
a label into pieces. No bound on $w_i$ is needed.

Let $B_i$ be pairwise disjoint measurable subsets of $[-1,1]$.
They need not exhaust the chart. Let $g\ge0$ be measurable, extended
by zero off their union. For $x\in J$ define
\begin{equation}\label{density}
 s_i(x,y)=\frac{y-w_i}{x-u_i},\qquad
 F_i(x,y)=(g\ind_{B_i})(s_i(x,y)),\qquad F=\sum_{i=1}^m F_i .
\end{equation}
Set every $F_i$ to zero for $x\notin J$. One can use Borel
representatives throughout. Indeed, at each fixed $x\in J$, the
preimage in $y$ of a slope-null set is null, and integration in
$x$ preserves this conclusion. In particular, for $q\ge1$,
\begin{equation}\label{diagonal}
 \int_{\R^2}F_i^q
  =\int_J (x-u_i)\dd x\int_{B_i}g(s)^q\dd s
  \le \int_{B_i}g^q .
\end{equation}

The two bounds that matter for the geometry are
\begin{equation}\label{chartgeometry}
 1/16\le x-u_i\le1,\qquad
 |b_i(s)-b_i(t)|\le |s-t|/16 .
\end{equation}
The first excludes a singularity at the midpoint. The second makes
$x s+b_i(s)$ strictly increasing and will hold also for the
quantiles of the intercepts.

\begin{lem}[Separated families]\label{cross}
Let $L,R$ be disjoint subfamilies of the labels, and write
$B_U=\bigcup_{i\in U}B_i$. Suppose that $h$ is $1/16$-Lipschitz
on $[-1,1]$ and that
\[
 b_i(s)\le h(s)\quad(s\in B_i,\ i\in L),\qquad
 b_j(t)\ge h(t)\quad(t\in B_j,\ j\in R).
\]
Then for $2\le q<\infty$,
\begin{equation}\label{crossineq}
 \int_{\R^2}\sum_{i\in L}\sum_{j\in R}F_i^{q-1}F_j
 \le Cq\,\|g\ind_{B_L}\|_q^{q-1}\|g\ind_{B_R}\|_q .
\end{equation}
The estimate also holds with the two powers interchanged on both
sides, and upon restricting the $B_i$ to measurable subsets.
\end{lem}

\begin{proof}
We may assume the right hand side
is finite and use bounded truncations of $g$ followed by monotone
convergence.

\smallskip
\noindent\emph{Geometry of an intersection.}
Suppose that a point $(x,y)$ contributes to this product, and put
$s=s_i(x,y)$ and $t=s_j(x,y)$. The equality $s=t$ is impossible
because $B_i$ and $B_j$ are disjoint. Define the nonnegative gaps
\[
 d_i(s)=h(s)-b_i(s),\qquad e_j(t)=b_j(t)-h(t).
\]
From $xs+b_i(s)=xt+b_j(t)$ we obtain
\begin{equation}\label{gapidentity}
 d_i(s)+e_j(t)=x(s-t)+h(s)-h(t).
\end{equation}
If $s<t$, the right hand side is at most $-(x-1/16)(t-s)<0$.
We therefore have $s>t$ and
\begin{equation}\label{gaps}
 (s-t)/16\le d_i(s)+e_j(t)\le 2(s-t).
\end{equation}
In particular, each pair belongs to at least one of the two regions
\begin{align}
 &d_i(s)>0,\qquad d_i(s)/2\le |s-t|\le32d_i(s), \label{firstregion}\\
 &e_j(t)>0,\qquad e_j(t)/2\le |s-t|\le32e_j(t). \label{secondregion}
\end{align}
Either region can be enlarged independently of the other family.

\smallskip
\noindent\emph{Change of variables.}
For distinct points the transformation $(x,y)\mapsto(s_i,s_j)$
is one-to-one on the part with $s_i\ne s_j$, since its inverse is
\[
 x=\frac{b_j(t)-b_i(s)}{s-t},\qquad y=xs+b_i(s).
\]
The rows of the derivative in the forward direction are
$(-s_i,1)/(x-u_i)$ and $(-s_j,1)/(x-u_j)$. Hence its absolute
Jacobian is
\[
 \frac{|s_i-s_j|}{(x-u_i)(x-u_j)} .
\]
By \eqref{chartgeometry}, the resulting product integral is bounded
by the integral of $g(s)^{q-1}g(t)/|s-t|$ over the corresponding
pairs in $B_i\times B_j$. If the points coincide then $s_i=s_j$
everywhere in the strip and the product vanishes. Thus no
change of variables is needed in that case.

\smallskip
\noindent\emph{Summation.}
Let $M$ denote the centred Hardy--Littlewood maximal operator on
$\R$. For any $a>0$ and nonnegative $\varphi$,
\begin{equation}\label{oneannulus}
 \int_{a/2\le |s-t|\le32a}\frac{\varphi(t)}{|s-t|}\dd t
 \le \frac{2}{a}\int_{|s-t|\le32a}\varphi(t)\dd t
 \le128M\varphi(s).
\end{equation}
In \eqref{firstregion}, for fixed $i,s$ the value of $a=d_i(s)$ is
independent of $j$. Sum over $j\in R$ using disjointness of the
$B_j$ and apply \eqref{oneannulus}. In \eqref{secondregion} we
instead fix $j,t$ and sum over $i\in L$. The total is bounded by
\begin{equation}\label{mtwo}
 C\int_{B_L} g^{q-1}M(g\ind_{B_R})
 +C\int_{B_R}g M(g^{q-1}\ind_{B_L}).
\end{equation}
For $1<u<\infty$ the maximal theorem gives
$\|M\|_{u\to u}\le C u/(u-1)$. Indeed, apply the weak $(1,1)$
bound at height $t/2$ to $\varphi\ind_{\{\varphi>t/2\}}$ and
integrate the distribution function against $ut^{u-1}\dd t$.
This gives
$\|M\varphi\|_u^u\le C2^u u\|\varphi\|_u^u/(u-1)$.
Now use H\"older's inequality in \eqref{mtwo} and the maximal
bound with $u=q$ and $u=q/(q-1)$. This proves \eqref{crossineq}
with the stated dependence on $q$. Interchanging the powers in
the same argument proves the other estimate.
\end{proof}

\section{Quantiles and mixed moments}\label{sec:ranks}

The preceding lemma applies to one separation of the intercepts.
We now make many such separations. Ordering the points once by
height would suffice if all first coordinates agreed. For varying
first coordinates an ordering at one slope can be reversed at
another. We construct a new order at each slope and keep the same
probabilities throughout.

\subsection{Quantiles at different slopes}

For now take $m$ labels and positive numbers $\lambda_i$ summing
to one. At each $s\in[-1,1]$, put the pairs $(b_i(s),i)$ in
lexicographic order. Assign consecutive half-open subintervals of
$[0,1)$ in that order, the one for label $i$ having length
$\lambda_i$. More explicitly set
\[
 \ell_i(s)=\sum_{j:\,(b_j(s),j)<(b_i(s),i)}\lambda_j,\qquad
 Q_i(s)=[\ell_i(s),\ell_i(s)+\lambda_i),\qquad
 r_i(s)=\ell_i(s)+\lambda_i/2 .
\]
We call $r_i(s)$ the rank of that line. All labels participate in
this ordering, even if $s\notin B_i$. For $0<\alpha<1$ put
\begin{equation}\label{quantile}
 h_\alpha(s)=\min\left\{b:\sum_{i:\, b_i(s)\le b}\lambda_i
                                    \ge\alpha\right\}.
\end{equation}
The minimum is one of the finitely many intercepts. The ranks
are measurable by the explicit comparisons above.

\begin{lem}\label{order}
The function $h_\alpha$ is $1/16$-Lipschitz. Moreover
\begin{align*}
 r_i(s)<\alpha &\ \Longrightarrow\ b_i(s)\le h_\alpha(s),\\
 r_i(s)\ge\alpha &\ \Longrightarrow\ b_i(s)\ge h_\alpha(s).
\end{align*}
If $\alpha$ belongs to the interior of $Q_i(s)$, then
$h_\alpha(s)=b_i(s)$.
\end{lem}

\begin{proof}
The set of indices with intercept at most $h_\alpha(s)$ has total
weight at least $\alpha$. Each of their intercepts at $t$ is at most
$h_\alpha(s)+|s-t|/16$. This bounds $h_\alpha(t)$ from above.
Interchanging $s,t$ gives the Lipschitz assertion.

The total weight strictly below $b_i(s)$ is at most $\ell_i(s)$.
The total weight at or below it is at least $\ell_i(s)+\lambda_i$.
For $r_i(s)<\alpha$ the former is strictly less than $\alpha$,
and for $r_i(s)\ge\alpha$ the latter is at least $\alpha$.
Both comparisons apply to an interior point of $Q_i(s)$.
These arguments include ties among the intercepts.
\end{proof}

\begin{lem}[Disjointness at a point]\label{gap}
Fix $(x,y)$ with $x\in J$. Consider all labels with
$s_i=s_i(x,y)\in B_i$. The intervals $Q_i(s_i)$ for these
labels have disjoint interiors. In particular, if $i\ne j$
are two such labels, then
\begin{equation}\label{gapineq}
 |r_i(s_i)-r_j(s_j)|\ge\frac{\lambda_i+\lambda_j}{2}.
\end{equation}
\end{lem}

\begin{proof}
Suppose some $\alpha$ lies in two interiors. By Lemma~\ref{order},
\[
 y=xs_i+h_\alpha(s_i)=xs_j+h_\alpha(s_j).
\]
For $s>t$ we have
\[
 xs+h_\alpha(s)-xt-h_\alpha(t)
 \ge (x-1/16)(s-t)>0.
\]
Thus $s_i=s_j$. This contradicts $B_i\cap B_j=\varnothing$.
The distance between the centres of two intervals with disjoint
interiors is at least half the sum of their lengths.
\end{proof}

There is also a direct description at the intersection point.
Compute $s_k=(y-w_k)/(x-u_k)$ for \emph{all} labels, including
inactive ones, without clipping to the chart. At $s=s_i$,
\[
 b_k(s_i)-b_i(s_i)=(x-u_k)(s_i-s_k).
\]
Thus $Q_i(s_i)$ is exactly the interval of label $i$ in the order
of decreasing $s_k$, breaking ties by increasing index. This gives
another proof of Lemma~\ref{gap}. The quantile graphs are still
needed below to separate the two children in slope space.

\begin{figure}[htb]
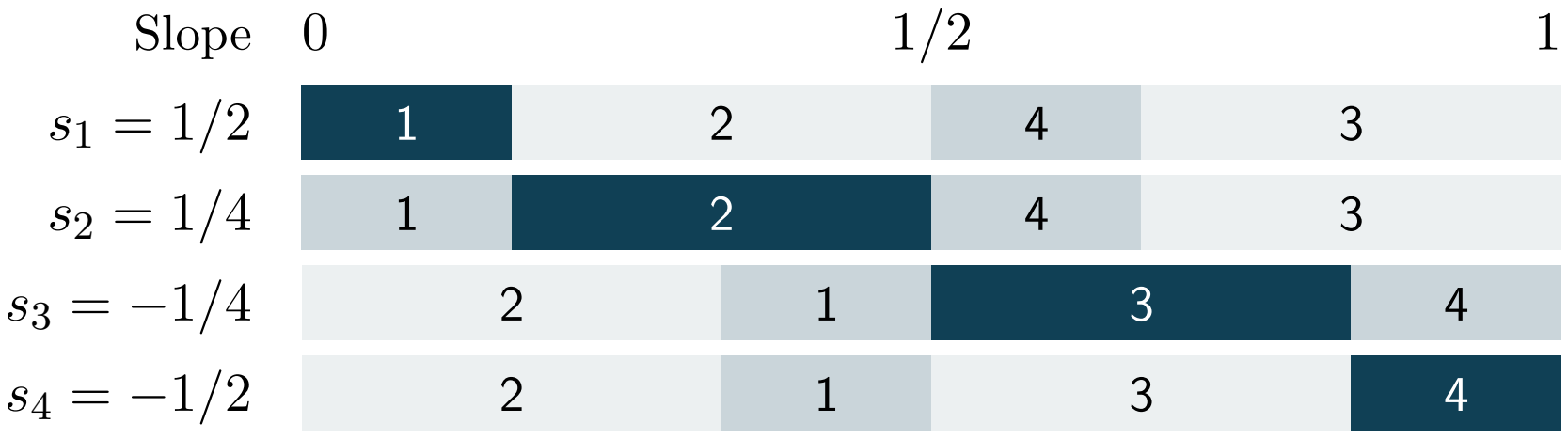

\centering
\begingroup
\setlength{\fboxsep}{0pt}
\setlength{\tabcolsep}{4pt}
\newcommand{\rcell}[3]{\colorbox{#1}{\makebox[#2][c]{%
 \rule[-4pt]{0pt}{15pt}\sffamily\small #3}}}
\newcommand{\rsel}[2]{\rcell{ink}{#1}{\textcolor{white}{#2}}}
\newcommand{\rone}{\rcell{ink!22}{42pt}{1}}
\newcommand{\rtwo}{\rcell{ink!8}{84pt}{2}}
\newcommand{\rthree}{\rcell{ink!8}{84pt}{3}}
\newcommand{\rfour}{\rcell{ink!22}{42pt}{4}}
\begin{tabular}{@{}r@{\hspace{10pt}}l@{}}
 \small Slope & \makebox[252pt]{$0$\hfill $1/2$\hfill $1$}\\[3pt]
 $s_1=1/2$  &\rsel{42pt}{1}\rtwo\rfour\rthree\\[3pt]
 $s_2=1/4$  &\rone\rsel{84pt}{2}\rfour\rthree\\[3pt]
 $s_3=-1/4$ &\rtwo\rone\rsel{84pt}{3}\rfour\\[3pt]
 $s_4=-1/2$ &\rtwo\rone\rthree\rsel{42pt}{4}
\end{tabular}
\endgroup
\caption{Each row orders all four labels by increasing intercept
at the indicated slope. The dark interval in row $i$ is $Q_i(s_i)$.
Their interiors are disjoint even though the order changes at zero.}
\label{fig:orders}
\end{figure}

For a concrete example, take the four intercept functions and
probabilities
\[
 32(b_1,b_2,b_3,b_4)=(-1-2s,-1,1,1-2s),\qquad
 6\lambda=(1,2,2,1).
\]
At $(1/8,0)$ we solve $4s+32b_i(s)=0$ for each label. The four
slopes are $1/2,1/4,-1/4,-1/2$. Take the $B_i$ to be small
disjoint intervals about them. See Figure~\ref{fig:orders}.

\subsection{Splitting by rank}

For a half-open dyadic interval $Q\subset[0,1)$ define
\[
 B_{i,Q}=\{s\in B_i:r_i(s)\in Q\},\qquad
 F_{i,Q}=\ind_{\{s_i\in B_{i,Q}\}}F_i
\]
on the strip, and put the functions equal to zero elsewhere.
Let $Q_-$ and $Q_+$ be its left and right children.
By Lemma~\ref{order}, the two collections of pieces are separated by
$h_\alpha$ for $\alpha$ the midpoint of $Q$. A single label can
occur in both collections, on disjoint subsets of $B_i$. Treat
these as two copies of the same point when applying
Lemma~\ref{cross}.

For a set of labels $U$ put $F_U=\sum_{i\in U}F_i$ and
$g_U=g\ind_{B_U}$. The point of the next estimate is the absence
of a factor depending on the size of the second family.

\begin{prop}[Mixed moment]\label{high}
Let $U,V$ be nonempty sets of labels which are disjoint or
identical, and $M=\# U$. For $2\le q<\infty$,
\begin{equation}\label{highineq}
 \int_{\R^2}F_U^{q-1}F_V
 \le C^q L_q(M) M^{q-2}\|g_U\|_q^{q-1}\|g_V\|_q ,
\end{equation}
where $C$ is absolute,
$L_2(M)=1+\log M$ and, for $q>2$,
\[
 L_q(M)=\min\left\{1+\log M,\left\lceil\frac{q-1}{q-2}\right\rceil\right\}.
\]
\end{prop}

\begin{proof}
Recompute the ranks using only $U\cup V$. For disjoint groups
assign half the probability uniformly to each group. If $U=V$ use
the uniform distribution on $U$. In either case
$\lambda_i\ge1/(2M)$ for $i\in U$.

Fix a point in the strip and a label $j\in V$ with $F_j>0$ there.
Call an index $i\in U$ active if $F_i>0$ at the point. For each
active $i\ne j$ let $Q(i,j)$ be the smallest dyadic interval
containing the two ranks and set
\[
 w_{ij}=|Q(i,j)|^{-1/2}.
\]
If $j$ is itself active in $U$, put $w_{jj}=M$. We claim that
\begin{equation}\label{packing}
 \sum_{i\ {\rm active}}w_{ij}\le CM .
\end{equation}
Indeed, at depth $d$ all contributing $Q(i,j)$ are the unique
interval of length $2^{-d}$ containing the rank of $j$.
The ranks in $U$ have separation at least $1/(2M)$ by
\eqref{gapineq}, so there are at most $1+2M2^{-d}$ such indices.
If any $i\ne j$ occurs at this depth then
$2^{-d}>1/(4M)$ by the same lemma. Thus their number is at most
$6M2^{-d}$. Multiply by $2^{d/2}$ and sum to obtain \eqref{packing}.

By weighted H\"older at the point (an identity at $q=2$),
\begin{equation}\label{pointmixed}
 F_U^{q-1}F_j
 \le (CM)^{q-2}\sum_{i\ {\rm active}}
                 w_{ij}^{2-q}F_i^{q-1}F_j .
\end{equation}
Sum this inequality over $j\in V$ and integrate. The terms $i=j$
are present only if $U=V$. Their factor $M^{2-q}$ cancels
$M^{q-2}$, and \eqref{diagonal} gives a bound $C^q\|g_U\|_q^q$.

For $i\ne j$ group the terms by $Q=Q(i,j)$.
Write $g_{U,Q}=g\ind_{\bigcup_{i\in U}B_{i,Q}}$, and likewise
for $V$. When $i$ is in the left child and $j$ in the right
child, Lemma~\ref{cross} bounds the integral of the sum of the
products $F_i^{q-1}F_j$ restricted to these pieces by
\[
 Cq\,\|g_{U,Q_-}\|_q^{q-1}\|g_{V,Q_+}\|_q .
\]
Indeed the restrictions defining $Q(i,j)$ are precisely the two
child conditions on the individual slopes. The other orientation uses the reversed powers in
Lemma~\ref{cross}. For each depth $d$, H\"older in $Q$ and
disjointness of the slope pieces give a bound
$2Cq\|g_U\|_q^{q-1}\|g_V\|_q$ for the two orientations together.
Only depths with $2^{-d}>1/(4M)$ can occur. The weights
in \eqref{pointmixed} satisfy
\[
 \sum_{0\le d<\log_2(4M)}2^{-d(q-2)/2}\lesssim L_q(M)
\]
by counting terms and, for $q>2$, summing the infinite geometric
series. This and $q\le2^q$ prove \eqref{highineq}.
\end{proof}

\section{From a selection of rays to the circle}\label{sec:circle}

We first prove a bound for an arbitrary measurable selection of a
label at each direction. This order of operations lets us choose
the maximizing label after inserting its weight.

\subsection{Duality on one strip}

Fix a chart as in Section~\ref{sec:cross}. First take finitely many
centres $a_i=(u_i,w_i)$ with unrestricted first coordinates.
Let $i(s)$ be a measurable choice of index on the chart, and let
$B_i=\{s:i(s)=i\}$. We may restrict attention to a measurable
subset of the chart. Divide the indices into groups
\[
 \mathcal S_l=\{i:l/16\le u_i<(l+1)/16\},\qquad l\in\mathbb Z .
\]
In group $l$ write $u'_i=u_i-l/16$ and
$f_l(x,y)=f(x+l/16,y)$. For a nonnegative dual function $g$ the
group pairing is
\begin{equation}\label{pairing}
 \sum_{i\in \mathcal S_l}\int_{B_i}g(s)
 \int_{1/4}^{1/2}|f_l((u'_i,w_i)+tv(s))|\dd t\dd s .
\end{equation}
Set $x=u'_i+t/\sqrt{1+s^2}$. For $|s|\le1$ and $1/4\le t\le1/2$,
\[
 1/8<1/(4\sqrt2)\le x\le1/16+1/2<1.
\]
Also $y=w_i+(x-u'_i)s$. First changing $t$ to $x$ and then $s$
to $y$ at fixed $x$, the density relative to $\dd x\dd y$ is
\[
 \frac{\sqrt{1+s^2}}{x-u'_i}\le16\sqrt2 .
\]
We can enlarge the domain to the strip $x\in J$ since the
integrands are nonnegative. In the notation of \eqref{density}
with $u'_i$ in place of $u_i$, \eqref{pairing} is bounded by
\[
 C\int_{\R^2}|f_l(x,y)|F^{(l)}(x,y)\dd x\dd y,\qquad
 F^{(l)}=\sum_{i\in \mathcal S_l}F_i .
\]
After translating back, the functions
$\widetilde F^{(l)}(x,y)=F^{(l)}(x-l/16,y)$ are supported on
strips $x\in J+l/16$. At most $15$ of these strips meet a point,
including endpoints. Therefore for any $1<q<\infty$,
\begin{equation}\label{overlap}
 \left\|\sum_l\widetilde F^{(l)}\right\|_q^q
 \le 15^{q-1}\sum_l\|F^{(l)}\|_q^q .
\end{equation}
The first coordinates of the original centres may be spread over
an arbitrarily long interval.

\subsection{Inserting the weights at the square exponent}

The following elementary summation will also be used for a fixed
line of midpoints. Consider any finite family of nonnegative
densities $F_i$ and data $g_i$ on disjoint sets. Write $F_U$
and $g_U$ for the respective sums over $U$.

\begin{lem}\label{insert}
Suppose that for identical or disjoint nonempty groups $U,V$,
\begin{equation}\label{groupineq}
 \int F_U F_V\lesssim \min\{a(U),a(V)\}\|g_U\|_2\|g_V\|_2 ,
\end{equation}
where $a(U)\ge1$. If $c_i\ge0$ and
$a(U)(\min_{i\in U}c_i)^2\le1$ for every nonempty $U$, then
\[
 \int\left(\sum_i c_i F_i\right)^2\lesssim\sum_i\|g_i\|_2^2 .
\]
\end{lem}

\begin{proof}
Discard zero coefficients and let $U_j$ consist of indices with
$2^j\le c_i^{-2}<2^{j+1}$, $j\ge0$. For a nonempty group
$a(U_j)\le2^{j+1}$. Thus \eqref{groupineq} bounds the left side by
\[
 C\sum_{j,k}2^{-|j-k|/2}\|g_{U_j}\|_2\|g_{U_k}\|_2
 \lesssim\sum_j\|g_{U_j}\|_2^2\le\sum_i\|g_i\|_2^2 .
\]
\end{proof}

Apply the lemma in each group $\mathcal S_l$, with
$g_i=g\ind_{B_i}$. Proposition~\ref{high} at $q=2$, used in
both orders, gives \eqref{groupineq} for $a(U)=1+\log\#U$.
Choose $c_i=(1+\log(1/\lambda_i))^{-1/2}$. In any nonempty $U$
at least one $\lambda_i$ is at most $1/\#U$, since
$\sum_i\lambda_i\le1$. This verifies the lemma's hypothesis.
By \eqref{overlap} the combined density with these coefficients
has norm at most $C\|g\|_2$. Inserting $c_i$ in \eqref{pairing}
and applying Cauchy--Schwarz and duality proves the bound for
$s\mapsto c_{i(s)}T_{a_{i(s)}}f(v(s))$.

Four rotations of the chart suffice for the circle, assigning
shared endpoints to just one chart. On each,
$\dd\sigma=\dd s/(2\pi(1+s^2))$. Rotating the centres and the input
preserves the planar norm. The selection estimate therefore holds
on $S^1$ with an absolute constant.

For a finite family choose the first label attaining the maximum
of the \emph{normalized} quantities $c_iT_{a_i}f(v)$.
This is a measurable choice by measurability of each integral.
For a countable family apply the finite estimate to the first $n$
terms using the same $c_i$ for every $n$. The truncated suprema
increase to the required one. Monotone convergence proves
\eqref{weighted}.

\subsection{The first power and exponents at least two}

We prove the upper bound of Theorem~\ref{analytic} for finite
lists. Truncation gives the general case since the functional
in \eqref{profile} cannot increase when the list is shortened.
Write $P=\Phi_r(c)$. Polar coordinates give
\begin{equation}\label{polar}
 \int_{S^1}T_a f\dd\sigma
 =\frac1{2\pi}\int_{1/4\le |z-a|\le1/2}
                  \frac{|f(z)|}{|z-a|}\dd z
 \lesssim \|f\|_1 .
\end{equation}
Summing with coefficients $c_i$ handles $r=1$.

For $r\ge2$, monotonicity and \eqref{profile} give
$c_i^r\le P^r/H_r(i)\lesssim P^r/(1+\log i)$. Also
\begin{equation}\label{raise}
 (T_a f(v))^{r/2}
 \le (1/4)^{r/2-1}T_a(|f|^{r/2})(v).
\end{equation}
Apply \eqref{weighted} with $\lambda_i=(2i^2)^{-1}$ to
$|f|^{r/2}$. This yields
$\|\cM_{\ba,c}f\|_r^{r/2}\le C P^{r/2}\|f\|_r^{r/2}$ as desired.

\subsection{Choosing the block length below the square estimate}

In the remaining range let
\begin{equation}\label{param}
 q=\frac r{r-1},\quad \alpha=\frac{2-r}{r}=\frac{q-2}{q},
 \quad L=\left\lceil\frac1{2-r}\right\rceil,\quad B=2^L .
\end{equation}
Then $L_q(M)\le L$ in Proposition~\ref{high}. The point of
the choice is that $1\le L(2-r)<2$, so $2\le B^{2-r}\le4$.
All constants below are absolute.

For $i<B$ we use $c_i\le P H_r(i)^{-1/r}
\lesssim P(1+\log i)^{-1/2}$. The maximal operator $V$ on these
indices has $L^2$ norm at most $CP$ by \eqref{weighted} and
$L^1$ norm at most $CBP$ by \eqref{polar}. H\"older on each
ray, with the same coefficient in both factors, gives
\[
 Vf\le V(|f|^r)^{(2-r)/r} V(|f|^{r/2})^{2(r-1)/r}.
\]
H\"older on the circle now gives
$\|V\|_{r\to r}\le CP B^{(2-r)/r}\lesssim P$.

For $j\ge1$ put
\[
 I_j=\{i:B^j\le i<B^{j+1}\},\qquad d_j=B^{j\alpha}c_{B^j}.
\]
Intersect $I_j$ with the list and use only $1\le j\le J_0$,
where $B^{J_0}$ is the last power of $B$ in the list. There is
nothing more to prove if $J_0=0$. The next estimate uses the
averages in \eqref{profile} to keep the constant bounded as
$r$ decreases to one.

\begin{lem}\label{sequence}
For $G_j\ge0$ and $1\le k\le J_0$ set
\[
 Y_k=\sum_{j=1}^k B^{-\alpha(k-j)/(q-1)}d_jG_j .
\]
Then
\begin{equation}\label{sequenceineq}
 \|dG\|_{\ell^q}\le\|Y\|_{\ell^q}
       \lesssim P L^{-1/r}\|G\|_{\ell^q}.
\end{equation}
\end{lem}

\begin{proof}
The last $L$ summands of $H_r(B^k)$ give
$H_r(B^k)\ge (L/4) B^{k(2-r)}$. In the sum of the first
$B^k$ powers of $c_i$ keep the disjoint intervals
$B^j/2<i\le B^j$ for $1\le j\le k$. By monotonicity,
\[
 P^r\ge \frac L8 B^{-k(r-1)}\sum_{j=1}^k B^j c_{B^j}^r
 =\frac L8\sum_{j=1}^k B^{-(k-j)(r-1)}d_j^r .
\]
For $0<t<1$ write $X_k(t)=\sum_{j\le k} t^{k-j}d_j^r$ with
the sum starting at $1$. We have bounded $X_k(\rho)$ for
$\rho=2^{-L(r-1)}$. We need the same bound for
$\sigma_0=2^{-(r-1)/2}>\rho$. Expanding the sums gives
\[
 X_k(\sigma_0)=X_k(\rho)+(\sigma_0-\rho)
   \sum_{\ell=1}^{k-1}\sigma_0^{k-1-\ell}X_\ell(\rho).
\]
Hence $\max_k X_k(\sigma_0)\le
(1-\rho)(1-\sigma_0)^{-1}\max_k X_k(\rho)$.
The ratio is bounded. For $r\le3/2$ we have $L=2$ and
$\rho=\sigma_0^4$, while for $r>3/2$ we have
$\sigma_0<2^{-1/4}$.

Divide the exponential weight in $Y_k$ equally between the
two factors in H\"older's inequality with exponents $r,q$.
Since
\[
 \frac{L\alpha r}{q-1}=L(2-r)(r-1)\ge r-1,\qquad
 \frac{L\alpha q}{q-1}=L(2-r)\ge1 ,
\]
we get
\[
 Y_k\le X_k(\sigma_0)^{1/r}
           \left(\sum_{j\le k}2^{-(k-j)/2}G_j^q\right)^{1/q}.
\]
Take the $\ell^q$ norm and sum the geometric series. The lower
bound in \eqref{sequenceineq} is the summand $j=k$.
\end{proof}

\subsection{Summing the mixed moments}

Return to a fixed slope chart and a fixed strip group
$\mathcal S_l$ in \eqref{pairing}. For each $j$ put
\[
 U_j=I_j\cap\mathcal S_l,\qquad
 Z_j=B^{-j\alpha}F_{U_j},\qquad G_j=\|g_{U_j}\|_q .
\]
Use zeros for empty groups. The indices in $I_j$ retain their
original numbering, even if many centres lie outside the strip.
The dual density with coefficients inserted is bounded by
$\sum_j d_j Z_j$ for the indices $i\ge B$.

For $j\le k$, Proposition~\ref{high} and $\#U_j\le B^{j+1}$ give
\begin{align}
 \int Z_j^{q-1}Z_k
 &\le C^q L B^{(j+1)(q-2)-j\alpha(q-1)-k\alpha}
                   G_j^{q-1}G_k \notag\\
 &\le C_1^q L B^{-\alpha(k-j)}G_j^{q-1}G_k .
 \label{offdiag}
\end{align}
Here $\alpha q=q-2$ and $B^{q-2}=(B^{2-r})^{q-1}\le4^{q-1}$.
In particular the size of $U_k$ has incurred no loss.

Let $S_k=\sum_{j\le k}d_j Z_j$ and $S_0=0$.
Since $S_k^q-S_{k-1}^q\le qd_k Z_k S_k^{q-1}$, Minkowski's
inequality in $L^{q-1}(Z_k\dd x\dd y)$ yields
\begin{align*}
 \int S_{J_0}^q
 &\le q\sum_k d_k
 \left(\sum_{j\le k}d_j\left(\int Z_j^{q-1}Z_k\right)^{1/(q-1)}
       \right)^{q-1}\\
 &\le C_2^q L\sum_k d_kG_k Y_k^{q-1}\\
 &\le C_2^q L\|dG\|_{\ell^q}\|Y\|_{\ell^q}^{q-1}
 \le C_3^q P^q L^{1-q/r}\sum_j G_j^q ,
\end{align*}
by \eqref{offdiag} and Lemma~\ref{sequence}. Since
$1-q/r=2-q<0$, the power of $L$ is at most one.

Finally $\sum_j G_j^q\le\sum_{i\in\mathcal S_l}\int_{B_i}g^q$.
Sum over strips using \eqref{overlap}, and apply duality and the
four charts as for \eqref{weighted}. All factors of the form
$C^q$ become absolute constants after the $q$-th root. Choosing a
maximizer of $c_iT_{a_i}f$ on the indices $i\ge B$ and adding the
estimate for $i<B$ completes the upper bound in \eqref{norm}.

\section{Area lower bounds}\label{sec:lower}

\subsection{From a set of segments to a weighted sum}

Suppose $(K,(a_i),(E_i))$ realizes $p$. Lift $\ang$ to $S^1$ by
giving both orientations of each direction the same label. The
resulting set of oriented directions with label $i$ has $\sigma$-mass
$p_i$. For each such direction the complete radial interval in
\eqref{annular} lies in $K$, so $T_{a_i}\ind_K(v)=1/4$.
By \eqref{weighted}, for every positive list with
$\sum_i\lambda_i\le1$,
\begin{equation}\label{areaprior}
 \frac1{16}\sum_i\frac{p_i}{1+\log(1/\lambda_i)}
 \le\left\|\sup_i
       \frac{T_{a_i}\ind_K}{\sqrt{1+\log(1/\lambda_i)}}\right\|_2^2
 \lesssim |K|.
\end{equation}
Set $\lambda_i=(2i^2)^{-1}$. The sum is at most one by the
integral test, and
$1+\log(1/\lambda_i)=1+\log 2+2\log i\lesssim1+\log i$.
This gives
\begin{equation}\label{ranklower}
 |K|\gtrsim R(p).
\end{equation}
The argument works as well when admissibility is known only for
almost every direction and the positive-mass labels have full
measure.

If the midpoints are prescribed on a line at distinct heights
$w_i$, Theorem~\ref{fixed} gives the stronger inequality
\begin{equation}\label{locallower}
 |K|\gtrsim
 \sum_i\frac{p_i}{1+d_0(\{w_1,\ldots,w_i\})}.
\end{equation}
Indeed use the inverse square roots of these denominators as
coefficients in \eqref{treenorm}. Since $2^{d_0(F)}\le\#F$
for finite $F$, this recovers \eqref{ranklower} on a line.
Any enumeration works in \eqref{locallower}, with the masses
permuted along with the points.

Given a fixed compact $K$ and a finite list of possible midpoints,
one can obtain a measurable choice without making an additional
assumption. Indeed
\[
 \{v\in S^1:I(a,v)\subset K\}
   =\bigcap_{|t|\le1/2}\{v:a+tv\in K\}
\]
is closed. Taking the first admissible point on $\ang$ gives
measurable sets. After ignoring labels of measure zero and sorting
the masses, \eqref{ranklower} yields
\begin{equation}\label{Nlower}
 |K|\gtrsim\frac{1}{1+\log N}\qquad
 (K\in\K(A),\ 1\le\# A\le N).
\end{equation}
One can alternatively use the finite unweighted $L^2$ bound
directly on $\ind_K$.

\subsection{The cost of positive thickness}

For clarity we give the classical estimate in the uniform form
we need. It requires neither a bound on the diameter of the set nor
a measurable choice of midpoints.

\begin{lem}\label{tube}
If $K$ is compact and contains a unit segment in each direction,
then $|K_\delta|\gtrsim D(\delta)$ for $0<\delta\le1/2$.
\end{lem}

\begin{proof}
Take $n=\lfloor1/\delta\rfloor$ directions at angles
$j\delta$, $0\le j<n$. Choose a segment in each direction and
form the closed rectangle $T_j$ of length one and width $\delta$
about it. Each lies in $K_\delta$. Since all differences of angles
are less than one radian, the intersection of the two infinite
strips for $i\ne j$ has area
\[
 \frac{\delta^2}{|\sin((i-j)\delta)|}\lesssim
          \frac{\delta}{|i-j|}.
\]
The diagonal term is $|T_j|=\delta$. Thus for $H=\sum_j\ind_{T_j}$,
\[
 \int H=n\delta\asymp1,\qquad
 \int H^2\lesssim n\delta\sum_{l=0}^{n-1}\frac{1}{1+l}
           \lesssim 1+\log(1/\delta).
\]
Cauchy--Schwarz on $K_\delta$ gives the assertion.
\end{proof}

By inclusion $K\subset K_\delta$, \eqref{ranklower} and
Lemma~\ref{tube} give the lower bound of Theorem~\ref{main} since
$\max(X,Y)\ge(X+Y)/2$ for $X,Y\ge0$. Similarly \eqref{Nlower} and
the lemma give the lower bound of Theorem~\ref{finite}, using
\[
 \max\big\{(1+\log N)^{-1},D(\delta)\big\}
 \asymp \frac{1}{\log(2+\min\{N,\delta^{-1}\})}.
\]
At $\delta=0$ only the midpoint bound is needed.

\subsection{Why the order of the weights is natural}

The weighted inequality permits any choice of the auxiliary
probabilities. We record that their optimization already produces
the correct order of magnitude, using only a rearrangement
argument.

\begin{prop}\label{variational}
For every list $p$ as in Theorem~\ref{main},
\begin{equation}\label{var}
 \sup_{\lambda_i>0,\ \sum_i\lambda_i\le1}
   \sum_i\frac{p_i}{1+\log(1/\lambda_i)}
 \asymp R(p).
\end{equation}
\end{prop}

\begin{proof}
The lower estimate follows from $\lambda_i=(2i^2)^{-1}$.
For the upper estimate fix a finite initial segment of length $n$.
Since $t\mapsto(1+\log(1/t))^{-1}$ increases on $(0,1]$, pairing
the largest of these $\lambda_i$ with the largest $p_i$ can only
increase the sum. This follows by swapping two inverted labels
and expanding the difference. In the resulting decreasing list
$\lambda_i^*$ one has $i\lambda_i^*\le1$. The rearranged sum
is therefore at most $\sum_{i\le n}p_i/(1+\log i)$. Pass to
the limit if the list is infinite.
\end{proof}

\section{A set with two uniform coordinate projections}\label{sec:digits}

We need a set with small projections in most directions while
both coordinate marginals remain uniform. For related random
projection arguments see Chang, Shmerkin and Suomala
\cite[Lemma~4.9]{CSS} and the recursive permutations of Hu, Shi
and Zhou \cite[Proposition~3.2]{HSZ}. We will choose the number
of children large enough that a whole permutation can avoid a
given level set. A tree estimate then controls the probability
of a hit, even after changing coordinates.

Call a function $f$ on $[0,1]$ admissible with constant $A\ge1$ if
\[
 A^{-1}(v-u)\le f(v)-f(u)\le A(v-u)\quad(0\le u<v\le1).
\]
Write $P_x(t,w)=f(w)+x g(t)$ for two such functions.
For subsets of the line the subscript $\eta$ has the same
neighbourhood meaning as in the plane.

Call a probability $\mu$ on the line $1$-regular with constant
$A$ if $S=\operatorname{supp}\mu$ has finite diameter $D_S>0$
and $r/A\le\mu(B(w,r))\le Ar$ for $w\in S$, $0<r\le D_S$.
Write $F(w)=\mu((-\infty,w])$ and $S(V)=S\cap F^{-1}(V)$.
Then $\mu(S(V))=|V|$ for intervals $V\subset[0,1]$ since
$F_\#\mu$ is uniform. For $E\subset[0,1]^2$ set
\[
 E^\mu=\{(t,w)\in[0,1]\times S:(t,F(w))\in E\},\qquad
 \Pi_x(t,w)=w+xg(t).
\]
When $\mu$ is the law of $f(U)$ for uniform $U$, it is $1$-regular
with constant at most $2A$ and the lift applies $f$ in the
second coordinate.
\begin{prop}\label{digits}
Given $f,g$ admissible with constant $A$, there is a compact
$Z\subset[0,1]^2$ supporting a probability measure with both
marginals Lebesgue measure, such that
\begin{equation}\label{projbound}
 \int_{-1}^1 |(P_x(Z))_\eta|\dd x
       \lesssim_A (1+\log(1/\eta))^{-1}\qquad (0<\eta\le1).
\end{equation}
The same $Z$ works with $g(t)+x f(w)$ in place of $P_x$.
It consists of all pairs of binary expansions related by a
permutation of words on successive blocks of digits. At an
increasing sequence of lengths $l_j\asymp_A2^j$ the first $l_j$
digits of either coordinate determine those of the other.

For any $1$-regular $\mu$ with constant $A$ there is also a $Z$
of the same digit form with
\begin{equation}\label{lifted}
 \int_{-1}^1 |(\Pi_x(Z^\mu))_\eta|\dd x
       \lesssim_A (1+\log(1/\eta))^{-1}\qquad (0<\eta\le1).
\end{equation}
\end{prop}

For this digit description we work with expansions. At a dyadic endpoint
we retain both choices. The map on expansions preserves the
fair product measure and yields a measurable map $t\mapsto w$
preserving Lebesgue measure by fixing a convention at endpoints.
At level $l_j$ the set is covered by $2^{l_j}$ closed squares
of side $2^{-l_j}$, one per row and per column. In particular
$0<\mathcal H^1(Z)<\infty$. 

\subsection{A probability estimate for paths}

For independent edges the estimate we need follows from the
conductance bound of Lyons, see \cite[Theorem~5.24]{LP}.
Here and in Section~\ref{sec:laws} several edges can depend on a single permutation. We record a version allowing
arbitrary dependence within a group of siblings.

\begin{lem}\label{survive}
In a finite rooted tree partition the edges leaving each vertex
into groups. In each group $G$ select a random subset of its
edges, independently over all groups in the tree. Let $P_G$ be
the probability that this subset is nonempty and $Q_G$ the
probability of reaching the parent by selected edges. Give the
group a length $d_G\ge0$, zero if $P_G=1$. If on each root-to-leaf
path the lengths sum to at least $t>0$, then the event $\mathcal E$ that
some path is fully selected satisfies
\begin{equation}\label{pathres}
 \mathbb P(\mathcal E)\le
             \frac{2}{t^2}\sum_{G:P_G<1} Q_G\,\frac{P_Gd_G^2}{1-P_G}.
\end{equation}
\end{lem}

\begin{proof}
Let $p_v$ be the probability of success below $v$ and $t_v$ the
minimum remaining length. Put $u_v=\phi(p_v)$, where
$\phi(p)=p/(1-p/2)$. The identity
\[
 \phi(a+b-ab)=\frac{\phi(a)+\phi(b)}{1+\phi(a)\phi(b)/4}
                  \le\phi(a)+\phi(b)
\]
bounds $u_v$ by $\sum_G\phi(a_G)$ at internal vertices, with
$a_G$ the chance of success through $G$. Indeed distinct groups
there use disjoint subtrees.

Write $q_e$ for the selection probability of $e$, and set
$S_G=\sum_{e=vw\in G}q_e u_w$. Condition on the selected subset
given that it is nonempty. For each such subset, success below
the selected edges uses independent subtrees. The identity
above and Jensen's inequality therefore give
$P_G\phi(a_G/P_G)\le S_G$ when $P_G>0$. Thus
\[
       \phi(a_G)\le
       \frac{S_G}{1+S_G(1-P_G)/(2P_G)} .
\]
For $0<P_G<1$ use $t_v\le d_G+\min_{e=vw\in G}t_w$ and
Cauchy--Schwarz to obtain
\[
  t_v^2\phi(a_G)\le\sum_{e=vw\in G}q_e t_w^2 u_w+
                          \frac{2P_Gd_G^2}{1-P_G}.
\]
At $P_G=0,1$ the inequality holds without the last term.
Now sum over groups and iterate. At the leaves $t_v=0$, and
at the root $p_v\le u_v$. The product of edge probabilities
leading to each group is $Q_G$.
\end{proof}

\subsection{Projections away from the axes}

Let $D=2^{l_*}$ be sufficiently large in terms of $A$. Start in
$T\times V\subset[0,1]^2$, with $d=|V|>0$. Divide each side
into $D$ equal parts. Retain the $D$ children corresponding to
a uniform permutation of the rows, one in each column. Repeat
independently in every retained rectangle, sampling the
permutations in advance at all potential parents. Use closed
rectangles with separate addresses at boundaries. After $N$
steps the union $E_b$ corresponds to a permutation of the
binary words of length $b=Nl_*$.

\begin{lem}\label{offaxis}
Let $\mu$ be $1$-regular and $g$ admissible, both with constant
$A$. If $d/2\le |x||T|\le d$, then for every $y\in\R$,
\[
 \mathbb P\{y\in(\Pi_x(E_b^\mu))_{d2^{-b}}\}
                 \lesssim_A (1+b)^{-1}.
\]
Consequently
$\mathbb E\,|(\Pi_x(E_b^\mu))_{d2^{-b}}|
\lesssim_A (d+\operatorname{diam} S(V))/(1+b)$.
\end{lem}

\begin{proof}
Fix $y$ and let $N\ge1$. Call a rectangle a candidate if it
contains $(t,F(w))$ with $w\in S$ and
$|w+xg(t)-y|\le dD^{-N}$. Within any potential parent each
horizontal subinterval can be paired with at most $C_A$ vertical
subintervals to produce candidate children, and conversely.
Here $C_A$ is independent of $D$.

Indeed let $u$ be the probability length of a vertical child.
Across a horizontal child $xg$ has range between $u/(2A)$ and
$Au$. Since $dD^{-N}\le u$, the possible heights for this child
lie in an interval of length $(A+2)u$. The distribution function
$F$ is $O_A(1)$-Lipschitz by upper growth. This gives the first
bound, also at grid endpoints. Conversely for a probability
interval $B$ of length $u$, the heights $S(B)$ can be covered
by $O_A(1)$ intervals of length $2u$. For $u\le D_S$ take a
maximal $u$-separated subset. Disjoint balls of radius $u/3$
at its points have mass $\gtrsim_A u$ each, and their union has
mass $O_A(u)$ since $F$ is Lipschitz and $F_\#\mu$ is uniform.
Larger $u$ are immediate. Each covering interval allows only
$O_A(1)$ horizontal children by the lower bound on the range
of $xg$ and monotonicity.

Take $D>2C_A$. In the bipartite graph of noncandidate pairs
every degree exceeds $D/2$. Any set of at most $D/2$ columns
has at least as many neighbours, and any larger set meets all
rows. By Hall's theorem a permutation misses every candidate,
with probability at least $1/D!$.

Use the tree of prefixes of terminal candidates. All outgoing
edges at a parent form one group and have length one in
Lemma~\ref{survive}. The number of candidate rectangles at depth
$j$ is $O_A(D^j)$ by the same horizontal count on the level-$j$
grid. Each history there has probability $D^{-j}$. The lemma
now gives $O_A(N/N^2)$ for the hit probability, as claimed
since $l_*$ depends only on $A$. Finally the possible ordinates
range over length at most $\operatorname{diam}S(V)+(A+2)d$.
Integrate in $y$, using boundedness when $N=0$.
\end{proof}

\subsection{Changing the relative digit scales}

\begin{proof}[Proof of Proposition~\ref{digits}]
We prescribe a permutation of the input words on each block,
using successive blocks with disjoint sets of digit positions.
First consider the band $2^{-k-1}\le |x|\le2^{-k}$, $k\ge0$.
Suppose $l$ positions have already been assigned. On the next
$b+k$ digits use the permutation
\begin{equation}\label{shiftwords}
 (U,V)\longmapsto (V,\pi(U)),\qquad |U|=b,\quad |V|=k ,
\end{equation}
where $\pi$ is a permutation generated as in Lemma~\ref{offaxis}.
Here $|U|$ denotes word length. When $k=0$ the word $V$ is empty.

Fix the previous input prefix and $V$ in \eqref{shiftwords}.
The horizontal interval $T$ has length $2^{-l}$, the vertical
probability interval $B$ has length $d=2^{-l-k}$. Within this
rectangle the next $b$ local digits are $U,\pi(U)$ irrespective
of the continuation. Apply Lemma~\ref{offaxis}, using regularity
constant $2A$ if the measure is induced by $f$. The intervals
$B$ tile $[0,1]$ as the prefix and $V$ vary, since the previous
blocks are bijections. By monotonicity, $\sum_B\operatorname{diam}
S(B)\le2D_S\lesssim A$ (a gap at a shared endpoint can be counted twice).
Thus the sum of the expected lengths integrated over the band,
at thickness $2^{-l-k-b}$, is $O_A(2^{-k}/(1+b))$. Choose a
permutation attaining this bound. It works for smaller thicknesses
and every continuation. For the reversed estimate when $f,g$
are admissible use a separate block with the inverse rule and
their roles interchanged. For the one-sided version fill this
second block by the identity.

At stage $j\ge0$, for each $0\le k\le j$ use both blocks with
$b=l_*\lceil 2^{j-k/2}/l_*\rceil$. The cumulative length $l_j$ is
comparable to $2^j$ with constants depending only on $A$, since
rounding and the extra positions cost $O_A((1+j)^2)$ at this
stage. The resulting compact set $Z$
is the continuous image of the binary sequence space under the
two digit sums. Independent fair input digits give independent
fair output digits. The prefix assertion follows at every block
boundary.

For $\eta\le2^{-l_j}$ the completed stage bounds each required integral by
\[
 C_A\left(2^{-j}+\sum_{k=0}^j 2^{-k}2^{-j+k/2}\right)
 \lesssim_A 2^{-j}.
\]
The first term covers the unused central band by boundedness.
Use the largest completed stage with $l_j\le\log_2(1/\eta)$,
or boundedness if there is none.
\end{proof}

\begin{cor}\label{local}
Let $G$ consist of $(X,f(w)+Xg(t))$ with $|X|\le1/2$ and
$(t,w)\in Z$. If $|g|\le A$ then
\begin{equation}\label{localineq}
 |G_\eta|\lesssim_A (1+\log(1/\eta))^{-1},\qquad 0<\eta\le1 .
\end{equation}
\end{cor}
\begin{proof}
Over $|X|\le1/2$ use \eqref{projbound} with radius
$(1+A)\eta$, since moving $X$ by $\eta$ changes an ordinate
by at most $A\eta$. Boundedness suffices for $(1+A)\eta>1$.
The two outer strips have area $O_A(\eta)$.
\end{proof}

\begin{rem}[Favard length]\label{fav}
For $f=g$ the identity, both projection estimates give
$\operatorname{Fav}(Z_\eta)\lesssim (1+\log(1/\eta))^{-1}$,
where Favard length is the angular average of orthogonal
projection lengths. Use the two slope charts $|x|\le1$,
enlarging the radius by at most $\sqrt2$. This order is sharp.
If $\mu$ is the probability on $Z$, then $\mu(B(z,r))\le2r$
by a uniform marginal. Let $F_\theta$ be the projection of $\mu$
convolved with $\ind_{[-\eta,\eta]}/(2\eta)$. By Fubini,
\[
 \int_0^\pi\|F_\theta\|_2^2\dd\theta
 \lesssim \iint\frac{\dd\mu(z)\dd\mu(z')}{\max(\eta,|z-z'|)}
 \lesssim 1+\log(1/\eta).
\]
Indeed two projected points can be within $2\eta$ only on an
angular set of length $O(\min(1,\eta/|z-z'|))$. Sum dyadic
annuli, then use Cauchy--Schwarz and $\|F_\theta\|_1=1$.
By \cite[Theorem~A.1]{CSS}, nested dyadic covers with one
square per column at \emph{every} level have Favard length
$\gtrsim(\log n)/n$ at level $n$. In \eqref{shiftwords}, for
$k>0$ the first $b$ new input digits leave $V$ free. Even the
first new output digit can have either value.
\end{rem}

\section{Angular charts and tests for the norm}\label{sec:grid}

We use the same line of midpoints in every angular chart. This
allows both vertical rounding and uniform treatment of angles close
to either endpoint of $\ang$.

\subsection{A countable family of charts}

Index the charts by triples $\gamma=(e,\rho,\beta)$, where
$e\in\{-1,1\}$ and
\[
 (\rho,\beta)=(1,0)
 \quad\text{or}\quad
 (\rho,\beta)=(2^{-n},1),\qquad n=0,1,2,\ldots .
\]
Write $\rho_\gamma=\rho$. Define the linear map and angle
\begin{equation}\label{chartmap}
 L_\gamma(X,Y)=(e\rho X,Y+\beta X),\qquad
 \theta_\gamma(z)=\arctan\big(e(\beta+z)/\rho\big),
       \quad 0\le z\le1 .
\end{equation}
The images $J_\gamma=\theta_\gamma([0,1])$ have disjoint interiors
and cover $(-\pi/2,\pi/2)$. Indeed the absolute slopes run through
$[0,1]$ and $[2^n,2^{n+1}]$, with both signs. There are at most
four charts at any one value of $\rho$. We will use
\begin{equation}\label{chartscale}
 \frac{\rho}{\sqrt5}\le\cos\theta_\gamma(z)\le\rho,\qquad
 \frac{\rho}{5}\le|\theta_\gamma'(z)|\le\rho.
\end{equation}
These follow from
$1\le\rho^2+(\beta+z)^2\le5$ for the listed parameters.

A graph $Y=b+zX$, $|X|\le1/2$, maps to
\[
 (e\rho X,\ b+(\beta+z)X),\qquad |X|\le1/2 .
\]
It has length $\sqrt{\rho^2+(\beta+z)^2}\ge1$ and midpoint
$(0,b)$. Its central unit subsegment has unoriented direction
$\theta_\gamma(z)$, also when $e=-1$. The map fixes the vertical
axis pointwise. Its absolute determinant is $\rho$ and
$\|L_\gamma^{-1}\|\le3/\rho$, directly from the inverse
$(x,y)\mapsto(e x/\rho,y-e\beta x/\rho)$. Thus every compact
$F$ satisfies
\begin{equation}\label{expand}
 (L_\gamma F)_\eta\subset L_\gamma(F_{3\eta/\rho}),
 \qquad |(L_\gamma F)_\eta|\le \rho |F_{3\eta/\rho}| .
\end{equation}

For a choice of height depending only on the normalized slope
$z$ and used in every chart, the relevant probability measure is
\begin{equation}\label{nu}
 d\nu(z)=\pi^{-1}\sum_\gamma |\theta_\gamma'(z)|\dd z .
\end{equation}
Indeed this is the distribution of $z$ for a uniform direction.
By \eqref{chartscale} the density is bounded above and below.
The inverse $\psi$ of $z\mapsto\nu([0,z])$ is admissible with
an absolute constant and sends Lebesgue measure to $\nu$.

\subsection{Combining the charts}

For a compact $H\subset[-1/2,1/2]\times[-R,R]$, $R\ge1$, put
\begin{equation}\label{star}
 \mathcal U_R(H)=\big(\{0\}\times[-R-1,R+1]\big)
                 \cup\bigcup_\gamma L_\gamma H .
\end{equation}
This set is compact. Indeed as $\rho_\gamma\to0$ the horizontal
coordinates tend uniformly to zero and the heights stay in
$[-R-1,R+1]$. At scales bounded below only finitely many charts
occur.

\begin{lem}\label{global}
If $|H_\eta|\le C_0(a+D(\eta))$ for $0<\eta\le1/2$ and $a\ge0$,
then for all $0\le\delta\le1/2$,
\[
 |(\mathcal U_R(H))_\delta|\lesssim_{R,C_0}a+D(\delta).
\]
\end{lem}

\begin{proof}
For small $\delta>0$ use \eqref{expand} for
$\rho_\gamma\ge\sqrt\delta$. The radius is at most $3\sqrt\delta$,
$D(3\sqrt\delta)\lesssim D(\delta)$ and $\sum_\gamma\rho_\gamma<\infty$.
The remaining charts and the vertical interval, with their
neighbourhoods, occupy a strip of width $O(\sqrt\delta)$ and
bounded height. Use boundedness for larger $\delta$ and continuity
from above at zero.
\end{proof}

\subsection{Lower bounds by averaging translates}

Take the set $G$ in Corollary~\ref{local} for
$f(w)=w-1/2$ and $g(t)=t$. One translated and scaled copy
will test all coefficients in an initial segment.

\begin{proof}[Completion of Theorem~\ref{analytic}]
Fix $N$ and assume that \eqref{prefixsep} holds for these $N$
points. Take $m=2^d\le N$, where $d$ is a nonnegative integer, and
put
\begin{equation}\label{testtranslate}
 \tau=\frac m{16N},\qquad \eta=\frac1m,\qquad
 f_z=\ind_{(3/8,z)+\tau G_\eta}\qquad (-2\le z\le2).
\end{equation}
By Corollary~\ref{local},
$\|f_z\|_r^r\lesssim \tau^2/(1+d)$ uniformly in $z$.

Fix $0\le s\le1/4$. There is a $b$ with $|b|\le1/2$ such that
$I((0,b),v(s))\subset G$. Let $t_0=(3/8)\sqrt{1+s^2}$.
For each $i\le N$ we have
\[
 (0,w_i)+t_0v(s)=(3/8,w_i+3s/8).
\]
Consequently
\begin{equation}\label{goodtranslations}
 |z-(w_i+3s/8-\tau b)|\le\tau\eta
 \quad\Longrightarrow\quad
 T_{(0,w_i)}f_z(v(s))\ge\tau .
\end{equation}
Indeed $[t_0-\tau/2,t_0+\tau/2]\subset[1/4,1/2]$, and this
piece of the ray differs from the translated short segment by a
vertical shift of at most $\tau\eta$.

The intervals in \eqref{goodtranslations} lie in $[-2,2]$. They
are disjoint by \eqref{prefixsep} since $\tau\eta=1/(16N)$.
Integration in $z$ gives
\[
 \int_{-2}^2(\cM_{\ba^\circ,c} f_z(v(s)))^r\dd z
 \ge\frac{\tau^r}{8N}\sum_{i\le N}c_i^r .
\]
The left side is measurable in $s$ by joint measurability of
the translated indicators and Tonelli's theorem. The witness
$b$ was used at a fixed slope only. Integrating over the arc
and using the norm bound for the inputs gives
\begin{equation}\label{scaleestimate}
 \|\cM_{\ba^\circ,c}\|_{r\to r}^r
 \gtrsim \tau^{r-2}(1+d)\frac1N\sum_{i\le N}c_i^r .
\end{equation}

For $r\ge2$ take $d=\lfloor\log_2 N\rfloor$. Then $\tau\ge1/32$
and $1+d=H_r(N)$. For $1\le r<2$ take
\[
 d=\min\big\{\lfloor\log_2 N\rfloor,\lfloor(2-r)^{-1}\rfloor\big\}.
\]
Here $m^{2-r}\le2$, so $\tau^{r-2}\gtrsim N^{2-r}$. Summing
the geometric series backwards gives
$H_r(N)\lesssim N^{2-r}(1+d)$.
Taking $r$-th roots in \eqref{scaleestimate} and then the supremum
over $N$ proves \eqref{norm} with absolute constants. For unit
coefficients on $P_N$ the same argument at this one $N$ proves
\eqref{plain}.
\end{proof}

\begin{cor}[Integrating through the midpoint]\label{full}
Replace the interval in \eqref{annular} by $[-1/2,1/2]$. For
$2<r<\infty$ the worst norm over placements with coefficients $c$
is comparable to $\Phi_r(c)$ with constants depending on $r$.
For $1\le r\le2$ the unweighted operator is unbounded
even for one midpoint.
\end{cor}

\begin{proof}
For the positive half split the integral over
$2^{-j}[1/4,1/2]$, $j\ge0$. At level $j$ the substitution
$t=2^{-j}u$ gives $2^{-j}T_{2^ja}f_j$ with
$f_j(z)=f(2^{-j}z)$ and
$\|f_j\|_r=2^{2j/r}\|f\|_r$. Take the weighted supremum, use
\eqref{norm} and sum $2^{-j(1-2/r)}$ for $r>2$.
Reflect $v$ to handle the negative half. The annular lower bound
continues to apply. At the origin and $r<2$, an indicator of a disk
of radius $\eta<1/2$ gives a ratio comparable to
$\eta^{1-2/r}$. At $r=2$ use
$|z|^{-1}\ind_{\{\eta<|z|<1/2\}}$. Its integral on each positive
radius is $\log(1/(2\eta))$, and its squared planar norm is
$2\pi\log(1/(2\eta))$. Let $\eta$ tend to zero.
\end{proof}

\section{Exact frequencies at all scales}\label{sec:prescribed}

We give both constructions in Theorem~\ref{main}. For prescribed
positions we distribute the mass using the two uniform marginals
in Proposition~\ref{digits}. For prescribed intervals we give a
capacity formula using a Cauchy process.

\subsection{Blocks of consecutive masses}

Make the first label a block of its own. If the mass already
used is $S>0$ and the remaining mass exceeds $S$, take the
shortest next block of mass at least $S$. Otherwise take the
entire remainder as the last block, if nonempty. There are only
finitely many blocks, even for an infinite list, since the
cumulative mass at least doubles until the final step.

In a block let $M$ denote its mass and $\mu$ its largest entry.
Except for the first block, $M\le2S$ since the overshoot is at
most $p_1\le S$. Except possibly for the last, $M\ge S$.
Consequently
\begin{equation}\label{blocks}
 \sum_{\rm blocks}\frac{M}{1+\log(M/\mu)}\lesssim R(p).
\end{equation}
Indeed the first block costs $p_1$. For each later block the
preceding one has mass at least $S/2$, and all preceding indices
are at most $S/\mu$ by monotonicity. Use that
$x/(1+\log(x/\mu))$ increases on $[\mu,\infty)$ to obtain
\[
 \frac{M}{1+\log(M/\mu)}\le\frac{2S}{1+\log(S/\mu)}
 \le 4\sum_{i\text{ in preceding block}}\frac{p_i}{1+\log i}.
\]

For a thickness $0\le\eta\le1/2$, call blocks with
$M<\sqrt\eta$ small. Apart from a possible last block they
form an initial part of total mass at most $2\sqrt\eta$.
For the others put $b=(\mu+\eta)/M$ and
$\Lambda(b)=1+\max\{0,\log(1/b)\}$. Then
\begin{equation}\label{blockscale}
 \sum_{M\ge\sqrt\eta}\frac M{\Lambda(b)}
         \lesssim R(p)+D(\eta).
\end{equation}
For $\mu\ge\eta$ use \eqref{blocks}. Otherwise
$b\le2\sqrt\eta$ and $1/\Lambda(b)\lesssim D(\eta)$.

\subsection{Positions given by quantiles}

Fix $\varphi$ and $w_i$ as in \eqref{positions}. Work first
in the normalized graph coordinates of Section~\ref{sec:grid}.
In a block starting at mass $S$, apply Proposition~\ref{digits}
with
\[
 f(w)=\frac{\varphi(S+Mw)-\varphi(S)}{M},\qquad
 g(t)=\frac{\psi(S+Mt)-\psi(S)}{M}.
\]
Both are admissible with constants depending only on $A$ in
\eqref{positions}. For $u=S+Mt$ in this block, take the output
$w$ of the map on digits. Use the label $i$ whose cumulative
mass interval contains $S+Mw$. More precisely, partition
$[S,S+M]$ into consecutive intervals of lengths $p_i$ using
the half-open convention. Assign the right endpoint to the
last label in a finite block and to the first label in an
infinite block. The output is uniform on the block for
uniform $u$ there, so the label has probability $p_i$ globally.
Assign each shared input endpoint to just one block.

Let $H$ be the closure of the union of the graphs
\[
 (X,w_i+X\psi(u)),\qquad |X|\le1/2 ,
\]
with these labels. It is bounded after a common vertical
translation. Set aside the graph for $w=1$ in the infinite
block, if present. There is at most one such input since
the digit map is bijective on expansions and $1$ has a
unique expansion. On all remaining graphs,
\[
 |w_i-\varphi(S+Mw)|\le A p_i+A p_i/2\le2A\mu .
\]

We claim
\begin{equation}\label{normgraph}
 |H_\eta|\lesssim_A R(p)+D(\eta)\qquad(0\le\eta\le1/2).
\end{equation}
The exceptional endpoint graph, if present, costs $O(\eta)$.
The small blocks lie in at most two cumulative intervals of
length $O(\sqrt\eta)$. On each, the slopes and heights vary by
$O_A(\sqrt\eta)$, so their thickened graphs cost $O_A(\sqrt\eta)$.
For each remaining block, at $|X|\le1/2$ the ordinates in
the neighbourhood of its retained graphs belong to
\[
 \varphi(S)+X\psi(S)+M\,(P_X(Z))_{\,C_A b}.
\]
The total vertical error is at most $2A\mu+2\eta$, including
the displacement in both coordinates since $|\psi|\le1$.
The cover is closed by compactness of $Z$ and continuity in $X$.
By \eqref{projbound} the cost after integration is
$O_A(M/\Lambda(b))$. If $C_A b>1$ use boundedness, since
$b\le2$ here. The outer strips $|X|>1/2$ cost $O_A(\eta)$
in total. This proves \eqref{normgraph} by \eqref{blockscale}.

After a common vertical translation, $H$ is contained in
$[-1/2,1/2]\times[-R,R]$ with $R\lesssim A$. Take
$\mathcal U_R(H)$ and undo the translation. Assign shared
chart endpoints to one chart and the vertical direction to
any label. By \eqref{nu} the prescribed frequencies are exact.
Lemma~\ref{global} proves the desired bound. This also completes
Theorem~\ref{finite}. For equal masses $R(p)\asymp(1+\log N)^{-1}$
by splitting at $\sqrt N$, and the ordered grid points differ
from $(0,t_i-1/2)$ by at most $1/(2N)$.

\subsection{The cost of a prescribed partition}

Suppose now that the actual intervals $E_i$ are prescribed.
They partition $\ang$, with lengths $\pi p_i$ in arbitrary order.
Let $s_i$ be their centres in coordinates $(\theta+\pi/2)/\pi$
on $[0,1)$ and let $d$ denote distance modulo one. Define
\begin{equation}\label{cap}
 \mathcal E(\alpha)=\sum_{i,j}\frac{\alpha_i\alpha_j}
                              {p_i+p_j+d(s_i,s_j)},\qquad
 \mathsf C(E)=\sup_{\alpha}\frac{(\sum_i\alpha_i)^2}{\mathcal E(\alpha)} ,
\end{equation}
where $\alpha$ ranges over nonzero finitely supported nonnegative
vectors. Use the same definition for subfamilies, with capacity
zero for the empty family. Dropping interactions between groups
and using Cauchy--Schwarz shows that the capacity of a union
is at most the sum of the capacities. The diagonal gives
$\mathsf C(E)\le2\sum_i p_i$.

\begin{thm}[Prescribed angular intervals]\label{capthm}
For every such partition,
\[
 \inf_{K\ {\rm realizing}\ (E_i)} |K_\delta|
       \asymp\mathsf C(E)+D(\delta),\qquad 0\le\delta\le1/2 .
\]
One realization with distinct midpoints in $\{0\}\times[-1,1]$
gives the upper bound at every scale.
\end{thm}

For the lower bound let $S_i$ be the double sector swept out by
the assigned segments. It has area $\pi p_i/4$ and is contained
in a strip of width $O(p_i)$ about its middle line.
For $i\ne j$, $d(s_i,s_j)\ge(p_i+p_j)/2$ by disjointness.
Intersecting strips as in Lemma~\ref{tube} gives
$|S_i\cap S_j|\lesssim p_i p_j/d(s_i,s_j)$. Thus
$\|\sum_i(\alpha_i/p_i)\ind_{S_i}\|_2^2\lesssim\mathcal E(\alpha)$.
Apply Cauchy--Schwarz on $K$ and then Lemma~\ref{tube}.

\subsection{Sampling a Cauchy process at the interval centres}

Let $B(t)$ be a standard symmetric Cauchy process started at zero.
Its increments over disjoint time intervals are independent,
with density $u/(\pi(u^2+y^2))$ for an increment of duration $u$.
For a common radius an image estimate of Khoshnevisan,
Schilling and Xiao \cite[(3.8)--(3.9)]{KSX} applies to this
process with drift. We give a two-sided martingale proof for
varying radii. On one chart the denominator in \eqref{cap} is
comparable, after rescaling, to the maximum of two widths and a
slope difference. The companion draft \cite{comp} obtains a tube
placement for that kernel by independent shifts on a tree.
We do not use that result here.

\begin{lem}\label{hit}
For $c>0$ let $z_i\in[0,1]$, $r_i>0$ satisfy
$|z_i-z_j|\ge c(r_i+r_j)$ for $i\ne j$.
Write $\mathsf C_z$ for \eqref{cap} with $p_i$ replaced by $r_i$
and $d(s_i,s_j)$ by $|z_i-z_j|$. If $|X|\le A$, $A\ge1$, then
\[
 \mathbb E\left|\bigcup_i
 [B(z_i/2)+Xz_i-Ar_i,B(z_i/2)+Xz_i+Ar_i]\right|
 \lesssim_{c,A}\mathsf C_z .
\]
\end{lem}

\begin{proof}
Take a finite list in increasing order of $z_i$. For
$K_{ij}=(r_i+r_j+|z_i-z_j|)^{-1}$ let $\lambda$ minimize the
energy on the probability simplex, with minimum $e=1/\mathsf C_z$.
The right derivative towards the $i$th point mass is
$2(\sum_j K_{ij}\lambda_j-e)\ge0$. First consider the indices
with forward potential $\sum_{j\ge i} K_{ij}\lambda_j\ge e/2$.

Write $V_j$ for the random intervals and set
$F(y)=\sum_j(\lambda_j/r_j)\ind_{V_j}(y)$. At a fixed $y$ take
the martingale of conditional expectations of $F(y)$ given the
process up to times $z_i/2$. On $\{y\in V_i\}$ its value at $i$
is at least a constant times the forward potential. Indeed for
$j>i$ put $h=z_j-z_i$. The required future increment ranges
over an interval of length $2Ar_j$ within distance
$A(h+r_i+r_j)$ of zero. Its density there is $\gtrsim_{c,A}1/h$
since $r_i+r_j\le h/c$. The term $j=i$ is already known.

The weak $(1,1)$ martingale maximal inequality bounds the
probability of coverage by these indices by
$C_{c,A}\mathbb E F(y)/e$. Integrate in $y$ using $\int F=2A$.
For the remaining indices the backward potential is at least
$e/2$. Subtract $B(1/2)+X$ from all intervals. In reversed
time $z'=1-z$ the centres have the same joint law as
$B(z'/2)-Xz'$, by stationary independent symmetric increments.
Apply the forward argument with the \emph{whole} reversed vector
$\lambda$. Translation preserves union length pathwise. Pass to countable
lists by monotone convergence.
\end{proof}

\begin{proof}[Completion of Theorem~\ref{capthm}]
Group the labels by a chart $\gamma$ containing their central
angle $\pi s_i-\pi/2=\theta_\gamma(z_i)$, resolving ties once.
Write $C_\gamma$ for the capacity of each group. In that chart
$p_i\le\cos\theta_\gamma(z_i)\le\rho_\gamma$ since the angle
is at least $\pi p_i/2$ from either endpoint of $\ang$. Hence
$C_\gamma\lesssim\rho_\gamma$, by disjointness of the intervals
with centres in a chart of length at most $\rho_\gamma$.

We claim
\begin{equation}\label{capjoin}
 \sum_\gamma C_\gamma\lesssim\mathsf C(E).
\end{equation}
Handle the two charts with $\beta=0$ separately. For $\beta=1$
fix the sign and parity of $n$ in $\rho=2^{-n}$. Two different
charts in this class have normalized distance at least a constant
times the larger scale by \eqref{chartscale} on the intervening
chart. In finitely many nonempty groups choose vectors in
\eqref{cap} of total mass $C_\gamma$ in each and internal energy
at most $2 C_\gamma$. The interaction of one group with all
smaller scales is at most
$C C_\gamma \rho_\gamma^{-1}\sum_{\rho'<\rho_\gamma}\rho'
\lesssim C_\gamma$. Thus the combined energy is at most a
constant times the combined mass. This proves \eqref{capjoin}
by taking the supremum over finite collections in each class.

Write $G_z$ for the graph $Y=B(z/2)+zX$, $|X|\le1/2$, and let
$G$ be the closure of their union over $0\le z\le1$.
Almost surely $|G_\eta|\lesssim_B D(\eta)$ for $0<\eta\le1/2$
by Babichenko et al.\ \cite[Theorem~1.6]{BP}. Indeed use their
parameters $t=z/2$ and $a=2X$ for $X\ge0$, and reflect using
$-B$ for $X\le0$. Taking the closure is harmless upon doubling
the radius. With positive probability
$\sup_{t\le1/2}|B(t)|\le1$. On any finite time grid the chance
of an exit is at most $2\Pr(|B(1/2)|>1)<1$, by symmetry of
the remaining increment after the first exit. Pass to dense grids by right
continuity. Thus on an event of fixed positive probability both
this bound and the area estimate with a fixed constant hold.

In each group put $r_i=p_i/\rho_\gamma$ and
$H_\gamma=\bigcup_{i\text{ in group}}(G_{z_i})_{9r_i}$.
Here $d(s_i,s_j)\asymp\rho_\gamma|z_i-z_j|$, so
Lemma~\ref{hit} applies with $\mathsf C_z\asymp C_\gamma/\rho_\gamma$.
At $|X|\le10$ the vertical sections lie in the intervals of that
lemma for $A=18$, and all other sections are empty. Thus
\[
 \mathbb E\sum_\gamma \rho_\gamma|H_\gamma|
 \lesssim\sum_\gamma C_\gamma\lesssim\mathsf C(E).
\]
On the preceding positive probability event we can therefore
choose one path with $\sum_\gamma\rho_\gamma|H_\gamma|
\lesssim\mathsf C(E)$.

Perturb the heights $B(z_i/2)$ by less than $p_i$ to distinct
values in $[-1,1]$. The double sector on $E_i$ lies within
$2p_i$ of $L_\gamma G_{z_i}$, by the perturbation and the angular
error. Let $K$ be the closure of the union of these sectors.
For $\delta>0$ the finitely many sectors with $p_i\ge\delta$,
after closure and thickening, lie in the corresponding
$L_\gamma H_\gamma$ by \eqref{expand}. The others, including all
their limits, lie after thickening in
$(\mathcal U_2(G))_{3\delta}$. Lemma~\ref{global} and boundedness
give cost $O(D(\delta))$ for these. Let $\delta$ decrease to
zero to finish.
\end{proof}

\subsection{A dyadic evaluation of the capacity}

Put $k_i=\lfloor\log_2(1/p_i)\rfloor$. For each level-$k$
dyadic interval $Q\subset[0,1)$ set
$m_Q=\sum_{s_i\in Q,\,k_i\ge k}\alpha_i$. Then
\begin{equation}\label{treeenergy}
 \tfrac16\mathcal T\le\mathcal E(\alpha)\le6\mathcal T,\qquad
 \mathcal T=\sum_{k\ge0}2^k\sum_{|Q|=2^{-k}}m_Q^2 .
\end{equation}
For each pair put $b=\max(p_i,p_j,d(s_i,s_j))$. Its weights in
$\mathcal T$ sum to at most $\sum_{2^{-k}\ge b}2^k\le2/b$.
Conversely at the last such level the centres are in equal or
neighbouring cells, cyclically, and $1/b\le2^{k+1}$. Sum over
these pairs using $2m_Qm_{Q'}\le m_Q^2+m_{Q'}^2$.

For a finite list one can minimize $\mathcal T$ at unit mass
recursively. Mark the level-$k_i$ cell of each $s_i$. The minimum
in a subtree rooted at $Q$ of level $k$ is infinite for an empty
subtree and $2^k$ if $Q$ is marked. Otherwise it is
$2^k+(R_-^{-1}+R_+^{-1})^{-1}$, where $R_\pm$ are the child
minima. Indeed splitting unit mass costs an additional
$R_-t^2+R_+(1-t)^2$, with an empty child receiving zero.

\begin{proof}[Completion of Theorem~\ref{main}]
For \eqref{ordered}, in each block the centres lie in an interval
of length $M$. At every level from $\lfloor\log_2(1/M)\rfloor$
to $\lfloor\log_2(1/\mu)\rfloor$, all block labels contribute
to $O(M2^k)$ cells. By Cauchy--Schwarz the level costs at least
$c(\sum_i\alpha_i)^2/M$ for a vector supported on the block.
Thus its capacity is $O(M/(1+\log(M/\mu)))$ by \eqref{treeenergy}.
Subadditivity and \eqref{blocks} conclude the proof.
\end{proof}

\section{What the frequency distribution controls}\label{sec:profiles}

\subsection{Cumulative mass and examples}

For a decreasing probability list, let
\[
 P(t)=\sum_{i\le t}p_i\qquad(t\ge1)
\]
with $P(t)=1$ beyond the last index of a finite list. The
identity
\begin{equation}\label{layer}
 R(p)=\int_1^\infty\frac{P(t)}{t(1+\log t)^2}\dd t
\end{equation}
follows by writing $(1+\log i)^{-1}$ as the integral of the
kernel from $i$ to infinity and applying Tonelli's theorem.
In particular a list with larger partial sums has a larger or
equal value of $R$. This is a comparison of the costs up to
absolute constants by Theorem~\ref{main}.

\begin{ex}[Equal masses]\label{unifexample}
If $p_i=1/N$ for $1\le i\le N$, then
$R(p)\ge(1+\log N)^{-1}$. The first $\lfloor\sqrt N\rfloor$
terms contribute at most $N^{-1/2}$ and the remaining terms
contribute at most $2/(1+\log N)$. Hence the area order of the
finite midpoint problem can be achieved with exactly equal
frequencies. For $N=1$, the minimum area itself is $\pi/4$.
\end{ex}

\begin{ex}[Harmonic masses and testing one rank]\label{harmexample}
Write $h_N=\sum_{i=1}^N1/i$ and put $p_i=1/(ih_N)$ for
$i\le N$. The integral test gives
\[
 R(p)=\frac1{h_N}\sum_{i=1}^N\frac{1}{i(1+\log i)}
 \asymp\frac{1+\log(1+\log N)}{1+\log N}.
\]
On the other hand,
\[
 \sup_{1\le j\le N}\frac{P(j)}{1+\log j}
 =\frac1{h_N}\sup_{1\le j\le N}\frac{h_j}{1+\log j}
 \asymp \frac1{1+\log N}.
\]
For any list, testing only the first $j$ labels in the unweighted
$L^2$ estimate yields $|K|\gtrsim P(j)/(1+\log j)$.
This example shows why optimizing that single test can lose a
factor of order $\log\log N$. The weighted bound retains the
contributions from all ranks together.
\end{ex}

\begin{ex}[Reordering the intervals]\label{reorder}
Let $n\ge2$, $N=2^n$ and $L=n2^{n^2}$. In each of $N$ equal
cells of $[0,1)$ take first an interval of length $1/(nN)$,
then fill the rest with intervals of length $1/(NL)$.
For the decreasing list of lengths $R(p)\asymp n^{-2}$, by
Example~\ref{unifexample} on the two groups. In the displayed
order the cost at zero is comparable to $1/n$. Indeed the
long intervals have total length $1/n$ and the short ones have
capacity $O(1/\log(NL))$ by \eqref{treeenergy} on $[0,1)$.
For the reverse bound put mass $1/N$ at each long interval.
Its diagonal energy sums to $n/2$ and the off-diagonal sum
is $O(\sum_{j\le N}1/j)=O(n)$ by equal spacing.
\end{ex}

\begin{ex}[Critical coefficients]
The constants hidden in \eqref{fixedforms} cannot be uniform.
For $1<r<2$ take $c_i=i^{-(2-r)/r}$ for all $i\ge1$.
Then $\sup_i i^{2/r-1}c_i=1$, whereas
\[
 \Phi_r(c)^r\asymp\frac1{(r-1)(2-r)}
\]
with absolute constants. Indeed $H_r(N)\lesssim N^{2-r}/(2-r)$
and $\sum_{i\le N}i^{r-2}\le N^{r-1}/(r-1)$ by integration.
Take $N=2^k$ and let $k\to\infty$ for the reverse comparison,
using the geometric sum and the corresponding lower integral.
\end{ex}

\subsection{Entropy and the choice of probabilities}

Let
\[
 \mathsf H(p)=\sum_i p_i\log(1/p_i),\qquad
 J(p)=\sum_i\frac{p_i}{1+\log(1/p_i)} .
\]
Using $\lambda_i=p_i$ in \eqref{areaprior} and Jensen's inequality
gives
\begin{equation}\label{entropy}
 |K|\gtrsim J(p)\ge\frac{1}{1+\mathsf H(p)}.
\end{equation}
The final bound is read as zero for infinite entropy. Since
$i p_i\le1$, we have $J(p)\le R(p)$. Neither lower bound
in \eqref{entropy} is equivalent to $R(p)$ in general.

\begin{ex}[A distinguished mass]\label{entropyexample}
Let $n\ge3$, $M=\lceil\exp(n^2)\rceil$, and set
\[
 p_1=\frac1n,\qquad
 p_i=\frac{1-1/n}{M}\quad(2\le i\le M+1).
\]
The first term of $R(p)$ is $1/n$. The remaining sum is at most
$C/(1+\log M)$ by Example~\ref{unifexample}, with indices shifted
by one. Thus
\[
 R(p)\asymp \frac1n,\qquad
 J(p)\asymp\frac1{n(1+\log n)},\qquad
 (1+\mathsf H(p))^{-1}\asymp\frac1{n^2}.
\]
For the last two comparisons the small equal masses have
$\log(1/p_i)=n^2+O(1)$. The entropy here has the same order as
that of the uniform law on $M$ points, whose cost is of order
$1/n^2$.
\end{ex}

\subsection{Translated triangles of unequal widths}\label{sec:triangles}

For any finite partition of $[0,1]$ with successive endpoints
$0=s_0<s_1<\cdots<s_N=1$, write $q_i=s_i-s_{i-1}$.
For offsets $b_i\in\R$ define
\begin{align*}
 T_i&=\{(x,y):0\le x\le1,\ b_i+xs_{i-1}\le y\le b_i+xs_i\},\\
 Q_i&=\{(x,y):0\le x\le1,\ b_i+xs_i-q_i\le y\le b_i+xs_i\}.
\end{align*}
When $q_i=1/N$, the area-preserving map $(x,y)\mapsto(1-y,-x)$
sends the triangle with vertices $(u_i,0),(u_i+1/N,0),(u_i+i/N,1)$
to $T_i$ for $b_i=-u_i-i/N$. This is the triangle problem of
\cite[Problem~6.9]{GGTW} and \cite[Section~6.4]{CDW}.

\begin{cor}\label{tri}
Let $\mathsf C_z$ be the capacity in Lemma~\ref{hit} with
$z_i=(s_{i-1}+s_i)/2$ and $r_i=q_i$. Then
\begin{equation}\label{triineq}
 \inf_{(b_i)}\left|\bigcup_i T_i\right|
 \asymp\inf_{(b_i)}\left|\bigcup_i Q_i\right|\asymp\mathsf C_z .
\end{equation}
For $q_1\ge\cdots\ge q_N$ these quantities are comparable to $R(q)$.
\end{cor}

\begin{proof}
Since $0\le x\le1$, $T_i\subset Q_i$ and $|T_i|=q_i/2$.
On $T_i$ we have $|y-b_i-xz_i|\le xq_i/2\le q_i/2$.
Intersecting these strips gives
$|T_i\cap T_j|\le q_i q_j/|z_i-z_j|$ for $i\ne j$.
Weighted Cauchy--Schwarz as in Theorem~\ref{capthm} gives the lower bound.
Take $b_i=B(z_i/2)$. On $Q_i$ the error $y-b_i-xz_i$ lies in
$[-q_i+xq_i/2,xq_i/2]\subset[-q_i,q_i]$. Integrate Lemma~\ref{hit} in $x$
for the upper bound. The line and circle capacities are comparable
by splitting at $1/2$, using subadditivity and agreement on each
half. Now apply Theorems~\ref{main} and~\ref{capthm}.
\end{proof}

\section{Midpoints in a fixed subset of a line}\label{sec:fixed}

We prove Theorem~\ref{fixed}. Two features of
\eqref{sparse} will be used. A set of minimal diameter with
a given depth forces smaller depth in surrounding intervals.
Conversely a tree of large depth supplies many independent
choices of a midpoint at successively finer angular scales.

\subsection{An induction for the square estimate}

\begin{prop}\label{colupper}
The upper bound in \eqref{treenorm} holds for all $2\le r<\infty$.
\end{prop}

\begin{proof}
First take a nonempty finite $F\subset W$ of diameter at most
$1/8$. Write the points
as $a_i=(0,w_i)$ and, as in Section~\ref{sec:circle}, take
a selection with pairwise disjoint measurable sets $B_i\subset S^1$.
For $g\ge0$ put $g_i=g\ind_{B_i}$. Polar coordinates give
the dual densities
\[
 f_i(z)=\frac{\ind_{[1/4,1/2]}(r_i)}{2\pi r_i}\,
          g_i(v_{\theta_i}),\qquad z=a_i+r_i v_{\theta_i},
 \qquad \int f_i^2\lesssim\int g_i^2\dd\sigma .
\]
Here angles are taken modulo $2\pi$ and $f_i(a_i)=0$.
For $i\ne j$ write $r_i=r$, $r_j=t$, $\theta_i=\theta$,
$\theta_j=\phi$. Away from the vertical axis the two angles
determine the point uniquely. The Jacobian of $z\mapsto(\theta,\phi)$
has absolute value $|\sin(\theta-\phi)|/(rt)$, by taking the
determinant of the rows $(-\sin\theta,\cos\theta)/r$ and
$(-\sin\phi,\cos\phi)/t$. Hence $\int f_i f_j$ is the integral
over crossing pairs of
\[
 \frac{g_i(v_\theta) g_j(v_\phi)}{|\sin(\theta-\phi)|}
                   \dd\sigma(\theta)\dd\sigma(\phi).
\]
If $a$ denotes the shorter angular distance between $\theta$ and
$\phi$, then
$(1/8)^2\ge (r-t)^2+4rt\sin^2(a/2)$ gives $a<\pi/2$.
Taking determinants with $v_\theta$ in
$a_j-a_i=r v_\theta-t v_\phi$ yields
\begin{equation}\label{colangle}
 a\asymp|\sin(\theta-\phi)|
  = |w_i-w_j|\,|\cos\theta|/t .
\end{equation}

For $U,V$ identical or disjoint subsets of the indices, identify
each with its set of heights. We prove \eqref{groupineq} for
$f_U=\sum_{i\in U}f_i$ and $a(U)=1+d_0(U)$. By symmetry it
suffices to bound $\int f_U f_V$ by
\begin{equation}\label{colinduct}
 C(1+n)\|g_U\|_2\|g_V\|_2,\qquad n=d_0(U),
 \qquad g_U=\sum_{i\in U}g_i .
\end{equation}
For each $i\in U$, interactions with any collection of $j\in V$
for which $|w_i-w_j|\asymp R_i>0$ cost at most
\begin{equation}\label{chargecost}
 C\int_{S^1} g_i\,M_{S^1}g_V\dd\sigma .
\end{equation}
Indeed for fixed $\theta$ the other angles lie in one annulus
of radii comparable to $R_i|\cos\theta|$. Use disjointness and
the circle version of \eqref{oneannulus}, where $M_{S^1}$ averages
over centred arcs. An analogous bound holds with $V$ and $U$
interchanged. The total of these charges, a bounded number per
index on either side, is $O(\|g_U\|_2\|g_V\|_2)$ by the maximal
theorem. In particular between two groups separated by a cut
$b$ in height, charge the endpoint farther from $b$, with
$R_i=|w_i-b|$ if $i$ is that endpoint.

We prove \eqref{colinduct} by induction on $n$. If $n=0$, $U$
is a singleton. Charge every off-diagonal pair to its endpoint
in $V$, and use the diagonal estimate if $V=U$.
For $n\ge1$ choose $E\subset U$ of smallest diameter $D$ with
$d_0(E)=n$, and fix $w\in E$. Divide the central region
$|y-w|<32D$ into $128$ equal intervals. For
$k\ge0$ divide each side of
\[
 R_k\le |y-w|<2R_k,\qquad R_k=32D\,2^k,
\]
into 32 equal intervals. Resolve all boundary ties once.
A central piece has length $D/2$, so by minimality its portion
of $U$ has depth at most $n-1$. An outer piece has length $R_k/32$.
If its portion had depth $n$, it and $E$ would give a tree of
height $n+1$, since $R_k-D\ge8(R_k/32)$ and the new root
is still contained in $U$.

Regard the central region as region $-1$. Pairs of pieces in
the same or adjacent regions are estimated by the cut argument,
with a bounded number of cuts per piece. For pairs of regions
whose indices differ by at least two, charge the endpoint in the
outer region $k$. All the inner heights are at distance comparable
to $R_k$ from that endpoint, so \eqref{chargecost} applies to
them together. Thus interactions between distinct pieces cost at most
$C_0\|g_U\|_2\|g_V\|_2$. For each piece $P$ meeting both groups
use induction with $U\cap P,V\cap P$, which are still identical
or disjoint. Their bounds sum to at most $Cn\|g_U\|_2\|g_V\|_2$
by Cauchy--Schwarz over $P$. Taking $C\ge C_0$ and large enough
for the base case proves \eqref{colinduct}.

Normalize the right side of \eqref{treenorm} to one at $r=2$,
omitting the trivial cases of zero or infinite right side.
Lemma~\ref{insert} now bounds the weighted dual density.
For general finite $F$, partition the heights into intervals of
length $1/8$. The densities from each interval are supported in
its vertical coordinate range enlarged by $1/2$ at both ends.
These ranges have bounded overlap. Sum the square estimates and
apply duality with a maximizing selection. For $r\ge2$ apply
\eqref{raise} with coefficients $c(w)^{r/2}$ in the square bound.
\end{proof}

For the lower bound of \eqref{treearea}, fix
$K\in\K(A_W)$ and $\delta>0$. The heights in $W$ that occur
as midpoints in $K$ form a bounded set. Take a maximal
$8\delta$-separated subset $F$ of these heights. Then
$d_0(F)\le d_\delta(W)$ and $K_{8\delta}\in\K(A_F)$ by vertical
translation. Test Proposition~\ref{colupper} on $\ind_{K_{8\delta}}$
to obtain
\[
 (1+d_\delta(W))^{-1}\lesssim |K_{8\delta}|\lesssim |K_\delta| .
\]
The second inequality follows by covering a disk of radius
$8\delta$ by a bounded number of translates of a disk of radius
$\delta$. Since $d_\delta(W)\le d_0(W)$, continuity of area from
above for compact $K$ gives the lower bound also at zero.

For the construction we use the independent-edge case of
Lemma~\ref{survive}. Take singleton groups of length $1-q_e$
when the edge $e$ is selected with probability $q_e$. If $Q_e$
is the product through $e$ including $q_e$, then the probability
of a fully selected path is at most $2t^{-2}\sum_e Q_e(1-q_e)$
whenever every path has length at least $t>0$.
\subsection{Prescribing the masses on a tree}

\begin{proof}[Proof of Theorem~\ref{balanced}]
Translate the heights into $[0,1]$. For $n$ bounded in terms of
$\alpha$, assign consecutive intervals and use a fixed rectangle.
For larger $n$ we first assign each slope a set of possible
heights. This gives freedom to correct the frequencies later.
We fix a point in the plane to estimate its chance of being
covered, then fix a node to estimate the mass sent to it.

Write $m_v$ for the mass below $v$. The two children
have disjoint ordered convex hulls by \eqref{sparse}, and
\begin{equation}\label{shrink}
 D_{vb}\le D_v/8,\qquad
 \operatorname{dist}(W_{v0},W_{v1})\ge4D_v/5 .
\end{equation}
Let $\delta_*$ be one eighth of the smallest sibling gap. A
deepest path gives $\delta_*\le8^{-n}$. Put $\eta=3n\delta_*$.

\smallskip
\noindent\emph{Stopping by mass.}
Set $h=\lfloor\alpha n/8\rfloor$. Start at all nodes $u$ at depth
$h$, including also leaves reached earlier. Partition $[0,1]$ into
consecutive intervals $J_u$ of $\nu$-mass $m_u$, with $\nu$ from
\eqref{nu}. From each $u$ stop at the first node of mass less
than $2^{-\alpha n/2}$, possibly at $u$ itself. All leaves meet
this threshold. At each intervening node $v$ test a random choice
of child. There are at most $n2^{\alpha n/2}$ tested nodes.
Each has at least $2^{\alpha n/2}$ descendant leaves by the
mass hypothesis, hence a path of length at least $\alpha n/2$
below it. In particular
\begin{equation}\label{minsize}
 D_v\ge D_*:=8^{\alpha n/2}\delta_*,\qquad 6n\eta\le D_*
\end{equation}
for large $n$ depending only on $\alpha$.

At each tested $v$ mark a child of smaller mass, resolving ties
once. Fix $0<\lambda<1/2$ with
$-\lambda\log_2\lambda-(1-\lambda)\log_2(1-\lambda)<\alpha/8$.
Call a stopping node good if at least $\lambda n$ of the choices
from its start are marked. The other stops have total mass at most
$2^{-\alpha n/4}$. Indeed from each start the lists of marked
and unmarked choices are prefix-free. Padding with zeros to length
$n$ gives at most $\sum_{j\le\lambda n}\binom nj\le2^{\alpha n/8}$
bad lists by the binomial theorem. Multiply by at most $2^h$
starts and by the stopping threshold.

At each tested $v$ take the dyadic grid on $[0,1]$ of mesh
in $(D_v/2,D_v]$, using half-open cells and retaining $1$. For each pair $(v,I)$ of node
and cell choose $vb$ with probability $m_{vb}/m_v$, independently
over the pairs. Each $s\in J_u$ follows these choices to a stop
$v(s)$. For good stops allow every descendant height. Put
\[
 G'=\overline{\{(X,w+sX):|X|\le1/2,\ 0\le s\le1,\
             v(s)\text{ good},\ w\in W_{v(s)}\}}.
\]
We claim
\begin{equation}\label{randomarea}
                   \mathbb E |(G')_\eta|\lesssim_\alpha 1/n .
\end{equation}

\smallskip
\noindent\emph{The probability of covering a point.}
Fix $1/n\le |X|\le1/2$, a height $Y$ and a start $u$.
A hit from $J_u$ requires a candidate from some good stop $v$
below $u$, that is, a pair
\[
 s\in J_u,\quad w\in W_v,
 \qquad |Y-w-sX|\le3\eta ,
\]
whose list of tests succeeds. Indeed a point on an actual graph
can be chosen within $3\eta/2$ of a point in the neighbourhood.
The path to $w$ specifies the required choices up to the stop, and
$s$ specifies their cells.

Form the tree of distinct prefixes of candidate lists, skipping
the start if there are no candidates. Opposite choices at a
tested $v$ cannot use the same cell,
since then
\[
 4D_v/5\le |w-w'|\le |X|\,|s-s'|+6\eta
                     \le D_v/2+6\eta<4D_v/5.
\]
Moreover $(v,I)$ determines all earlier nodes and cells, since
meshes along a path are nested. Thus a pair contributes at most
one edge in the prefix tree. Its edge tests are independent, so we can
use the singleton case of Lemma~\ref{survive}.

At a tested $v$ descend $\ell=\lceil\log_8(1/|X|)\rceil$ further
levels, retaining earlier leaves. By \eqref{shrink}, $W_v$ is
covered by at most $2^\ell\le2|X|^{-1/3}$ intervals of length
at most $|X|D_v$. Each gives a slope interval of length at most
$D_v+6\eta/|X|\le2D_v$ by \eqref{minsize}. Hence candidates use
$O(|X|^{-1/3})$ cells at $v$.
The probability product just before the test at $v$ is $m_v/m_u$.
Counting the cells there and summing over the depths gives
\begin{equation}\label{prefixcount}
 \sum_e Q_e(1-q_e)\le \sum_e Q_e\lesssim
   |X|^{-1/3}\sum_{v\text{ tested under }u}m_v/m_u
   \le n |X|^{-1/3}
\end{equation}
up to an absolute factor.

Every path to a good stop has at least $\lambda n$ marked
choices, each with $q_e\le1/2$. Lemma~\ref{survive} with
$t=\lambda n/2$ gives hit probability $O_\alpha(|X|^{-1/3}/n)$
from $J_u$. The possible $Y$ lie in an interval of length
$D_u+|X|\,|J_u|+6\eta$. Their lengths sum to $O(1)$ over $u$
since $\sum_u D_u\le4^{-h}$ and there are at most $2^h$ starts.
Integrate first in $Y$ and then in $X$. The central and two
outer strips cost $O(1/n+\eta)$ in the bounding rectangle.
This proves \eqref{randomarea}.

\smallskip
\noindent\emph{Correcting the masses.}
Write $P_v$ for the random $\nu$-mass reaching $v$.
At a tested $v$, condition on the previous levels. Then $P_{v0}$
is a sum of independent Bernoulli variables times the arriving
cell masses, each at most $CD_v$. Its conditional mean is
$P_v m_{v0}/m_v$ and variance at most $CD_vP_v$. Consequently
the expected sum of the two child discrepancies is at most
$|P_v-m_v|+C\sqrt{D_v P_v}$ conditionally. Here the discrepancy
at $v$ means $|P_v-m_v|$. Starting masses are exact. Keeping
stopped discrepancies unchanged, we obtain
\begin{equation}\label{errmass}
 \Delta=\sum_{v\text{ stopped}} |P_v-m_v|,\qquad
 \mathbb E\Delta\lesssim\sum_{j\ge h}2^{-j},
\end{equation}
since at depth $j$ the sum of the $D_v$ is at most $4^{-j}$
and the sum of the $P_v$ at most one. Fix an outcome with
$|(G')_\eta|+\Delta\lesssim_\alpha 1/n$ by \eqref{randomarea}.

Counting cell endpoints shows that the assignment is constant
on $O(2^n+n2^{\alpha n/2}/D_*)$ intervals. Remove each stop's
excess in order, cutting at most one interval per stop. Reassign
this pool of $\nu$-mass $\Delta/2$ to deficient stops in order,
then subdivide each allocation among the descendant leaves with
the required masses. As $\nu$ is nonatomic this takes $O(2^n)$
additional cuts. Outside the pool and the final allocations to
bad stops all graphs were already allowed in $G'$.

Write $G''$ for the closure of the final graphs. At one fixed
height a slope interval of length $l$ costs $O(l+\eta)$ after
thickening, by vertical sections. As $d\nu/ds$ is bounded below,
\[
 |(G'')_\eta|\le |(G')_\eta|
 +C\left(\Delta+2^{-\alpha n/4}
       +\eta(2^n+n2^{\alpha n/2}/D_*)\right)
 \lesssim_\alpha 1/n .
\]
Indeed the two endpoint costs are at most $3n4^{-n}$ and
$3n^2 2^{-\alpha n}$ by the choices of $\delta_*$ and $D_*$.

\smallskip
\noindent\emph{Returning to directions.}
Take $\mathcal U_2(G'')$ in \eqref{star}, use the same slope
assignment in every chart and translate back. The law \eqref{nu}
gives the exact masses, assigning shared endpoints to one chart
and the vertical direction to any leaf. For $\delta\le\delta_*$
and $\rho_\gamma\ge1/n$ we have $3\delta/\rho_\gamma\le\eta$,
so \eqref{expand} and summability of the $\rho_\gamma$ give cost
$O_\alpha(1/n)$. The remaining charts and the vertical segment
cost $O(1/n+\delta)$ in a bounded strip. For the lower bound use
\eqref{Nlower} with at most $2^n$ points.
\end{proof}
\subsection{Completion and examples}

\begin{proof}[Completion of Theorem~\ref{fixed}]
Use Theorem~\ref{balanced} with equal masses on any tree
satisfying \eqref{sparse}. Taking the supremum of its possible
heights proves the upper bound in \eqref{treearea}. For the
lower bound of \eqref{treenorm}, apply this area bound at zero
to each nonempty finite $F\subset W$. On the indicator of the
resulting set, the weighted maximum is at least
$(\min_{w\in F}c(w))/4$ in every direction. Take the supremum
over $F$.
\end{proof}

For $W=\{0\}\cup\{2^{-j}:j\ge1\}$ we have $d_0(W)=1$ and
$m_W(0)\gtrsim1$. In a tree of height two the child containing
the largest leaf $w$ would have diameter at least $w/2$, yet
the gap is at most $w$.

For $W=\{0\}\cup\{1/j:j\ge1\}$ we have
$d_\delta(W)\asymp\log(1/\delta)$ for small $\delta>0$.
The upper bound follows from \eqref{shrink}. To see the lower
bound set $M=\lceil\delta^{-1/2}\rceil$. The heights with
$M\le j\le2M$ have gaps at most $M^{-2}$ in $[1/(2M),1/M]$.
Starting with this interval, retain the first and last
$1/32$ of each interval for
$\lfloor\log_{32}(M/64)\rfloor$ generations. Round one point
of each final interval to the indicated heights. At every split
the child length $l$ is at least $32/M^2$. The rounded child
diameters are at most $l+2/M^2$ and the gap is at least
$30l-2/M^2$, which gives \eqref{sparse} since $\delta\le4/M^2$.
Thus $m_W(\delta)\asymp D(\delta)$ for $\delta>0$ and
$m_W(0)=0$. Every fixed $K\in\K(A_W)$ has positive area by
countability, as in Section~\ref{sec:lower}.

\section{A prescribed law on a line}\label{sec:laws}

\begin{lem}\label{lawgraph}
For an atomless probability $\mu$ of compact support $S\subset\R$
there is a compact purely $1$-unrectifiable
$Z\subset[0,1]\times S$ with $\mathcal H^1(Z)\le1+\operatorname{diam}S$.
It contains the graph of a Borel map carrying Lebesgue measure to
$\mu$, injective off a null set.
\end{lem}

\begin{proof}
Start with $[0,1]\times\operatorname{conv}S$. In each closed
rectangle $J\times V$ with $W=|J|=\mu(V)>0$ subdivide $V$
consecutively into $k$ intervals $V_i$ of equal mass
$h=(W+|V|)/k$ for the measure $\mu+\mathcal L^1$.
Discard those with $w_i=\mu(V_i)=0$. Tile $J$ with closed
intervals $J_i$ of lengths $w_i$ in an order to be chosen.
The children $J_i\times V_i$ have diameter at most $h$.
In each coordinate the level intervals have disjoint interiors.

Call a child bad if $J_i$ is within $h$ of an endpoint of $J$,
or if another child of this parent is within $h$ of it in both
coordinates. We claim that the sum of $h$ over bad children can
be made arbitrarily small. Order by independent uniform keys
$U_i\in[0,1]$. Given $U_i,U_j$ with $|U_i-U_j|=t$, the gap $G$
between $J_i$ and $J_j$ is the sum of the other widths whose
keys lie between the two. For $h\le W/4$,
\[
 \mathbb P(G\le h\mid U_i,U_j)
 \le e\prod_{\ell\ne i,j}(1-t(1-e^{-w_\ell/h}))
 \le e\exp(-c t W/h),
\]
since $w_\ell\le h$ and the remaining widths sum to at least $W/2$.
Integration gives $O(h/W)$, also for a fixed endpoint using key
$0$ or $1$. If $\operatorname{dist}(V_i,V_j)\le h$, the possible
$V_j$ lie in an interval of length $5h$. Their number is at most
$5+\omega(5h)/h$, where $\omega(r)=\sup_{|I|\le r}\mu(I)$ over
intervals tends to zero by atomlessness. Thus the probability of
being bad tends uniformly to zero for this parent. Since
$kh=W+|V|$, the claim follows by averaging.

At level $n$ choose $k$ separately for each parent so all
$h\le2^{-n}$ and the total over bad children is below $2^{-n}$.
Let $Z$ be the intersection of the nested unions. The sum of
diameters at each level is at most $1+\operatorname{diam}S$,
and each retained vertical interval meets $S$. Following the
horizontal partition with half-open endpoints (keeping $1$)
gives a Borel graph on $[0,1]$. Its law is $\mu$ by testing
continuous functions, since the intervals have matching masses
and vanishing mesh. Off the preimages of the countably many
vertical endpoints, each height determines a unique path.

The limsup of the bad rectangles has zero $\mathcal H^1$ measure
by the summable covers. For every other $z\in Z$, at all sufficiently
late levels its child is at distance at least $h$ from the rest
of $Z$ outside that child. The endpoint condition handles other
parents. No regular $C^1$ arc through $z$ can have density one
in $Z$ there. Indeed, parametrize by
arclength from $z$. For small $h$, parameters in $[2h,3h]$
give points at distance greater than $h$ from $z$. The last
visit to the child in $[0,3h]$ therefore ends before $2h$.
The next $h/2$ of arclength misses $Z$ by separation.
The density theorem on arcs gives pure unrectifiability.
\end{proof}

\begin{proof}[Proof of Theorem~\ref{laws}]
Take any interval of directions of positive length and parametrize
its closure affinely by $\theta(s)$, $0\le s\le1$.
For an atomless law take the compact union of all segments
specified by $(s,w)\in Z$ at angle $\theta(s)$ and height $w$.
On compact subintervals avoiding the vertical we can replace
$s$ by $u=\tan\theta(s)$ by a bi-Lipschitz change of coordinates.
The image is still purely unrectifiable and has finite length.
By the Besicovitch--Federer theorem \cite[Theorem~18.1]{Mat},
its projection $(u,w)\mapsto w+xu$ has length zero for almost
every $x$. This projection covers the vertical section at $x$.
Fubini and countable exhaustion give area zero, since vertical segments lie on one line. The
graph in Lemma~\ref{lawgraph} realizes the law for normalized
length on the interval. Conversely an atom of mass $t$ forces
area at least $\pi t/4$ by polar coordinates.

For finite $F$ we may use finite unions of angular intervals at
arbitrarily small extra cost. Indeed, partition $\ang$ into
half-open intervals of length at most $\eta$ and reassign within
each cell consecutive intervals of the original lengths for each
atom. The segments lie in the $\eta$-neighbourhood of the old
compact set. Use continuity from above. Thus for finite
$F\subset F'$ we have
\[
  M_F\le M_{F'}\le M_F+(\pi/4)\mu(F'\setminus F)
\]
by adding closed double sectors in the unused directions.

To see that $M_F$ tends to $M(\mu)$ along any finite exhaustion
of the atoms, put $t=\mu_{\rm at}(\R\setminus F)$. In a finite
interval assignment as above reserve the first $\pi t$ radians
of $\ang$ for the omitted atoms. Move any displaced portions to
unused intervals outside this range, which have sufficient total
length. This adds at most $\pi t/4$ in area. Within the reserved
range use consecutive intervals of the required lengths. Their
segments, including the closure, lie in a vertical strip of
width at most $\pi t$ and height $1+\operatorname{diam}S$, where
$S=\operatorname{supp}\mu$. Fill the remaining finitely many
intervals, if any, each with the normalized atomless part by
the first paragraph. Half-open intervals fix the assignment
at the endpoints. Hence $0\le M(\mu)-M_F\lesssim_S t$.
Passing to the limit in the finite comparison proves \eqref{lawcost}.
\end{proof}

\subsection{The quantitative construction in one chart}

We first assume a very weak lower bound, and remove it at the
end by splitting the law among angular charts. In this subsection
$g$ is admissible in the sense of Section~\ref{sec:digits}, with
constant $G$ and $|g|\le G$.

\begin{prop}\label{lawchart}
Fix $A,G\ge1$ and $0<\beta\le1$. There exists $a>1$ with the
following property. Suppose $\rho$ is a probability on $[0,A]$,
$L\ge1$, $\kappa>0$, and
\begin{enumerate}
\item $\rho(J)\le L|J|^\beta$ on intervals,
\item $\rho(I)\ge\kappa|I|^a$ on dyadic intervals of positive
mass and length at most one.
\end{enumerate}
There is a Borel map $b$ carrying Lebesgue measure on $[0,1]$
to $\rho$, with values in $\operatorname{supp}\rho$, such that
\begin{equation}\label{eq:chartlaw}
 H=\overline{\{(X,b(t)+Xg(t)): |X|\le1/2,\ 0\le t\le1\}},
 \qquad |H_\eta|\lesssim_{A,G,\beta,\kappa}(1+\log L)D(\eta)
\end{equation}
for $0<\eta\le1/2$.
\end{prop}

Write $F$ for the distribution function of $\rho$. For a binary
word $v$ of length $j$, let $V_v$ be its closed dyadic interval
of length $2^{-j}$ and put
\[
 W_v=\{w\in\operatorname{supp}\rho:F(w)\in V_v\},
       \qquad D_v=\operatorname{diam}W_v .
\]
These are the available heights and their range after $j$
digits of the quantile have been specified. The sets are nested.
Since $F$ is continuous and $F_\#\rho$ is uniform,
\begin{equation}\label{eq:range}
 \rho(W_v)=2^{-j},\qquad D_v\ge (2^{-j}/L)^{1/\beta},\qquad
 \sum_{\substack{|v'|=j+l\\ v'\text{ extends }v}} D_{v'}\le2D_v .
\end{equation}
The factor two allows a gap of the support to occur at a shared
endpoint of probability intervals. In particular $\sum_{|v|=j}D_v\le2A$.
For lower growth we will need only one consequence. Each $W_v$
is covered by at most two closed intervals of length
$O_{A,\kappa,a}(2^{-j/a})$. Indeed choose a dyadic length $r$
comparable to $2^{-j/a}$ with $\kappa r^a>2^{-j}$, using the
trivial bound on the finitely many initial scales. If three
positive cells of this length had closures meeting $W_v$, the
middle cell would lie between two points of $W_v$ and have mass
at most $2^{-j}$. Closures of the positive cells cover the support.

At each stage we permute words. The input digits are those of
$t$, the output digits those of the height quantile. A step at
output prefix $v$ reads a set of $\ell$ unused input positions
and applies a permutation of the $2^\ell$ words to obtain the
next $\ell$ output digits. The positions are determined by $v$.
We allow the permutation to depend on the input bits read so far.
Once every position up to a common length $n$ has been read,
the resulting map of $n$-letter words is a bijection. Indeed
given an output, read it in order, inverting each permutation
after recovering the preceding input bits. This ensures exact
masses regardless of the permutations chosen.

The purpose of reading bits out of order is geometric. In the
band $2^{-k-1}<|X|\le2^{-k}$ the candidate parameters $t$ for a
fixed ordinate and a prefix $v$ lie in an interval of length
$O_G(2^k D_v)$, up to a thickness error. We will sometimes read
a block of positions around this scale. Some of the positions
must still be free to let the permutation rule out a hit.
Also, reading too many fine positions prematurely would create
too many possible histories for a single ordinate. The next
lemma addresses both requirements.

\subsection{Choosing the positions}

Take $R=\lceil 8/\beta\rceil$, put $M=100R$, and choose
$\tau=2^{-d}$ with $d=\lceil 10^5/\beta\rceil$.
Choose the least integer $C$ with $2^C>64G/\tau$, and set
\[
 B=C+3M,\qquad W=2B+1,\qquad P=16W .
\]
All these constants are fixed before $a$ in Proposition~\ref{lawchart}
is chosen. At a stage with the first $h$ positions already used, put
\begin{equation}\label{eq:wordlengths}
         m=2h,\qquad n=Rm,\qquad K=\lceil\log_2 m\rceil .
\end{equation}
Take $h$ a multiple of $P$, sufficiently large in terms of the
fixed constants, with $m\ge\log_2 L$. We prepare the next $n-h$
positions. For a prefix $v$ and band $k$ put
\[
                  r=r(v,k)=\lfloor-\log_2 D_v\rfloor-k.
\]
Thus $2^kD_v\le 2^{-r}<2^{k+1}D_v$.

\begin{lem}\label{digitschedule}
There is a rule of the preceding form, depending only on output
prefixes, with certain steps distinguished and assigned a band
$1\le k\le K$. At a distinguished step starting at $v$, $|v|=j$,
the following hold.
\begin{enumerate}
\item $m\le j<2m$ and
$\operatorname{dist}(W_{v00},W_{v11})\ge\tau D_v$.
\item $[r-B,r+B]\subset(h,n]$. We read all still unused positions
in this window. At least three in $[r-B,r-C]$ were unused.
\item Either all previously read positions are at most $r+B$ or
at most $P$ positions below $r-B$ remain unread.
\end{enumerate}
Except for a fraction $O(2^{-\gamma m})$ of the $n$-letter output
words, every band $k$ has at least $c_0m2^{-k/4}$ distinguished
steps along the word. Here $\gamma,c_0>0$ are fixed independently
of $L,\kappa,a$.
\end{lem}

\begin{proof}
Reserve the multiples of $M$ above $h$. An ordinary step reads
the first unused position that was either never reserved or
already released from reserve. Initially none are released. For a distinguished step use
the window in the statement. The following rules specify the
steps and the releases.

Work through $k=K,K-1,\ldots,1$ in this order. Request
$\lceil c_0m2^{-k/4}\rceil$ distinguished steps at band $k$
before going to the next, choosing $c_0$ so that the total is
at most $m/(2P)$ for large $m$. As the depth increases $D_v$
cannot increase, and $k$ cannot increase either. In particular
$r$ never decreases.

Read ordinary bits until depth $m$. Split the output depths
from $m$ to $2m-1$ into $m/P$ blocks of length $P$. In each
block starting at $j_0$ look for at most one distinguished step.
More precisely, scan
\[
                 j_0+P/4\le j<j_0+P/2
\]
for the first prefix with the separation in part 1, reading
ordinary bits until then. If there is none, use ordinary steps
throughout. At the first such prefix check that the window is
inside $(h,n]$ and strictly to the right of every previous
distinguished window. If either check fails, finish the block
with ordinary steps. Otherwise release all reserved positions
strictly below $r-B$. If part 3 holds, take the distinguished
step. Every multiple of $M$ in the window is still unused,
so part 2 holds. This step takes at most $W$ bits. Finish the
block with ordinary steps, whether or not part 3 held. Once all
requests are met, or at depth $2m$, complete the stage by reading
all remaining positions up to $n$ in increasing order. Ordinary
steps never run out of positions, since there are more than $2m$
unreserved ones available initially.

We first count the blocks lost solely through part 3. If some
previously read position exceeds $r+B$, it was read in an
ordinary step. Hence all unreserved positions below $r-B$ have
been read. If more than $P$ positions there remain unread, they are
all released multiples of $M$, and at least $P/2$ of them are
filled in the rest of this block. They can be charged only once.
Thus at most $2n/(MP)=m/(50P)$ blocks are lost in this way.

For the other checks use a uniform output word and abbreviate
$D_{v|j}$ by $D_j$ along its path. A window cannot run past $n$
by \eqref{eq:range}, since $D_j\ge 2^{-3m/\beta}$ for $j\le2m$.
Except on a set of probability $O_A(2^{-m/4})$ we have
$D_m\le2^{-3m/4}$, again by \eqref{eq:range}. Then all the
windows considered start above $h$.

The window is strictly to the right of all earlier ones if
$D_{j_0+P/4}\le 2^{-W}D_{j_0}$. Conditional on any prefix of
length $j_0$, failure has probability at most $2^{W+1-P/4}$
by \eqref{eq:range} and Markov's inequality. This is less than
$2^{-24}$. The chance that more than $m/(8P)$ blocks fail is
exponentially small in $m$, by conditioning successively on the
starts of any specified failing blocks and summing over the
at most $2^{m/P}$ choices.

It remains to count blocks in which the scan finds no separation.
At each $m\le j\le2m-3$ let $U_j$ indicate failure of separation
at depth $j$. Let $Z_j$ indicate that $U_j=1$ and that the next
three digits are $011$ or $100$. In that case $D_{j+3}\le\tau D_j$,
since both of these probability intervals lie strictly between
the first and last quarters. By monotonicity and the lower bound
for $D_{2m}$, in each residue class modulo three
\[
                \sum Z_j\le (3m/\beta+\log_2 A)/d .
\]
Conditioning on the first $j$ digits gives
$\mathbb E(2^{U_j/8-Z_j}\mid v|j)\le1$, since $2^{1/8}(7/8)<1$.
Iterate within a residue class. Markov's inequality shows that
$\sum U_j\ge m/192$ in that class has exponentially small
probability, by the choice of $d$. Thus apart from an exponentially
small exception fewer than $m/64$ levels fail separation.
An unsuccessful scan uses $P/4$ such levels, so it costs at
most $m/(16P)$ blocks in total.

The discarded blocks together account for less than half the
available blocks outside the stated exceptional set. This
proves the lemma.
\end{proof}

\subsection{Hitting a point with a permuted word}

\begin{proof}[Proof of Proposition~\ref{lawchart}]
Choose $a>1$ so close to one that
$R(1-1/a)<\gamma/2$, with $\gamma$ from Lemma~\ref{digitschedule}.
Take an initial $h$ satisfying the requirements there and
$h\lesssim_{A,G,\beta}1+\log L$. Start with the identity on the
first $h$ bits. At a subsequent stage the first $h$ bits are
already paired bijectively. Use the lemma for the next stage,
with $n$ becoming the new $h$ at its end.

For each possible history, consisting of the output prefix
and the values of the input bits already read, choose an independent
uniform permutation for the next step. Do this also for ordinary
steps. The permutation acts on input words in increasing order of
their positions. For a completed stage let $H_n$ consist of all
\[
                 (X,w+Xg(t)),\qquad |X|\le1/2 ,
\]
where $t$ lies in the closed interval of an input word and $w$
in $W_v$ for its corresponding output word of length $n$. We aim
for $\mathbb E|(H_n)_\eta|\lesssim 1/m$ with $\eta=2^{-n}$,
conditional on all earlier stages.

The exceptional words from the lemma cost
\[
         O_{A,\kappa,a,G}\big(2^{n-\gamma m}2^{-n/a}\big)
                          \lesssim_{\kappa,a,G}2^{-\gamma m/2}
\]
even after thickening. Indeed for each such word the input
interval has length $2^{-n}$ and the heights have the two-interval
cover following \eqref{eq:range}. Use vertical sections, including
an $O_G(\eta)$ error for motion in $X$. This is the only use of
the lower mass assumption.

Fix $2^{-k-1}<|X|\le2^{-k}$, $1\le k\le K$, and $Y\in\R$.
For each starting prefix of length $h$ take all pairs of full
input and nonexceptional output words extending the prescribed
pair at depth $h$ for which
\begin{equation}\label{eq:wordhit}
          |Y-w-Xg(t)|\le (1+G)\eta
\end{equation}
for some corresponding $t,w$, before imposing any of this stage's
permutations. A hit in the thickening requires such a pair if it
does not come from the exception. Arrange these candidates by
successive histories in a tree. At each history an edge specifies
both the input word read at the next step and the requested output.
It is selected if the permutation sends one to the other.
All edges leaving the history form a single group in
Lemma~\ref{survive}. Distinct histories cannot merge, since
the output determines how the previously read positions were
chosen. A history at depth $j$ has probability $2^{-(j-h)}$ of
being reached, as each step of length $\ell$ costs $2^{-\ell}$.

\smallskip
\noindent\emph{A positive probability of missing every candidate.}
Give length one to distinguished steps assigned to band $k$
and length zero to all others. Consider one length-one step
at prefix $v$ of depth $j$. Its window has centre $r=r(v,k)$
and it reads $\ell$ bits. From \eqref{eq:wordhit}, all candidate
$t$ at this prefix lie in an interval of length at most
\[
        G(D_v+2(1+G)\eta)/|X|\le4G\,2^{-r},
\]
using $\eta=o(D_v)$ uniformly at the tested levels.
For fixed values of all except three of the newly read bits,
chosen in $[r-B,r-C]$, at most one choice of those three bits is
possible. Indeed the input digits from $r-C+1$ through $r+B$ then
agree. Different choices of the three bits make the two parameters
differ by at least $2^{-r+C}-2^{-r-B}$, even allowing changes in
all positions preceding the window. This contradicts the length
bound. At most $2^\ell/8$ input words can therefore occur.

For any one of these input words the entire window agrees.
All earlier positions below $r-B$ must then agree among its
candidates too, by the same length bound. Thus the possible $t$
for this word vary by at most $2^{-r-B}$. The corresponding
heights vary by at most
\[
          G|X|2^{-r-B}+2(1+G)\eta<\tau D_v.
\]
By separation, either the first or the last quarter of the
$2^\ell$ output words is wholly unavailable to this input word.
There is a permutation missing every candidate. Assign each
of the at most $2^\ell/8$ inputs a distinct unavailable word
greedily, then complete the permutation. Its probability is
at least $1/(2^W)!$. This is a fixed positive number. Independence
of the edges of this group would in general be false.

\smallskip
\noindent\emph{Counting histories.}
For the fixed $X,Y$ and a fixed distinguished output prefix $v$
of band $k$, the number of possible input histories is at most
\begin{equation}\label{eq:history}
                        C_1(1+2^{j-r}) .
\end{equation}
Indeed if every previously read digit has index at most $r+B$,
the candidate interval for $t$ meets $O_{G,B}(1)$ dyadic intervals
at this depth. Otherwise by part 3 of the lemma at least
$r-B-1-P$ of the positions through $r-B-1$ have been read.
There are $O_G(1)$ possibilities for that whole prefix and at
most $j-r+B+1+P$ remaining read positions. In both cases $v$
itself fixes the set of read positions.

The possible ordinates for this $v$ range over length
$O_G(D_v+|X|2^{-h}+\eta)=O_G(|X|2^{-h})$. Indeed $v$ determines
the starting input interval and $r-B>h$. Integrating the sum of
the probabilities $Q_{\mathcal G}$ of the groups $\mathcal G$ at length-one steps in all starting trees,
we get by \eqref{eq:history}
\begin{align*}
 \int_\R\sum_{d_{\mathcal G}=1} Q_{\mathcal G}\,dY
 &\lesssim \sum_{j=m}^{2m-1}\ \sum_{\substack{|v|=j\\
                    v\ {\rm tested\ in\ band}\ k}}
    2^{h-j}(1+2^{j-r(v,k)})\,|X|2^{-h} \\
 &\lesssim \sum_{j=m}^{2m-1}\sum_{|v|=j}
                  (|X|2^{-j}+D_v)\lesssim_A m .
\end{align*}
In particular the factor $2^k$ in $2^{-r}$ is cancelled by
$|X|$ before summing over bands.

Every path has length at least $c_0m2^{-k/4}$. Apply
Lemma~\ref{survive} to each nonempty tree. The integrated
probability of a hit from the nonexceptional words is
$O(2^{k/2}/m)$ at this $X$. Integrating over the bands costs
$O(m^{-1}\sum_{k=1}^K2^{-k/2})$. The central and outer strips
cost $O(2^{-K}+\eta)$ in a fixed bounding rectangle. Including
the exceptional words proves the desired conditional expectation
bound.

Fix a choice attaining that bound and proceed to the next stage.
Fix binary expansions of $t$, using the all-ones expansion at
one. The output represents a uniform variable since each stage
is bijective. Apply a quantile of $\rho$ with supported endpoint
values to obtain the Borel map $b$. Its closed graph family
$H$ lies in every $H_n$, each a finite union of compact sets.
Consecutive $n$ differ by a fixed factor $2R$. Hence
$|H_\eta|\lesssim D(\eta)$ from the first completed stage onwards,
by monotonicity. Boundedness on the initial scales costs the
factor $1+\log L$ in \eqref{eq:chartlaw}.
\end{proof}

\subsection{Removing the lower bound}

\begin{proof}[Proof of Theorem~\ref{reglaw}]
The lower bound is Lemma~\ref{tube}. Translate the support into
$[0,A]$. We will use the preceding proposition with an absolute
$G$, say $G=10$, and the resulting $a>1$. There is a decomposition
\begin{equation}\label{eq:lawparts}
       \mu=\sum_{i\ge1}2^{-i}\rho_i
\end{equation}
into probabilities satisfying its assumptions with $L=2^i A$
and a common $\kappa>0$.

Indeed choose $\kappa$ so small that the sum of $\kappa |I|^a$
over all half-open dyadic cells of length at most one meeting
$[0,A]$ is at most $1/2$. This is possible since $a>1$. Starting
with any probability $\lambda$ there, repeatedly remove, at each
round, the union of all such cells of current mass strictly below
$\kappa |I|^a$. Each cell can be charged for positive mass at most
once. At least half the mass remains, and each cell of positive
remaining mass meets the lower bound, by continuity from above.
Normalising the remainder gives a probability $\rho\le 2\lambda$
with that lower bound. Start with $\lambda=\mu$ and repeat this
operation on the probability $2\lambda-\rho$. At step $i$ we have
$\rho_i\le 2^i\mu$. Iterating $\lambda=(\rho+(2\lambda-\rho))/2$
proves \eqref{eq:lawparts}.

Assign the $i$-th law to the two angular intervals parametrised by
$\pm\theta_i(t)$, where
\[
 d_i=\pi 2^{-i},\qquad
 \theta_i(t)=\pi/2-d_i(1-t/2),\qquad
                   g_i(t)=d_i\tan\theta_i(t),\quad 0\le t\le1 .
\]
Their combined normalised length is $2^{-i}$ and the conditional
law of $t$ is uniform. The $g_i$ are bounded by two and admissible
with the stated constant, since
$g_i'=d_i^2/(2\cos^2\theta_i)$ and
$d_i/\pi\le\cos\theta_i\le d_i$. For each $i$ take $H_i$ and $b_i$
from the proposition. The two linear maps
\[
                     (X,Y)\longmapsto (\pm d_i X,Y)
\]
send the segments to segments of length $d_i/\cos\theta_i\ge1$
and the required directions, preserving the midpoints. Take the
central unit segments. Resolve shared endpoints using one chart
and assign the vertical direction any supported height.
By \eqref{eq:lawparts} this gives the exact law.

The union of the images of the $H_i$, together with a bounded
vertical interval containing all their limiting heights and the
vertical segment, is compact. As in Lemma~\ref{global}, for small
$\delta>0$ the charts with $d_i\ge\sqrt\delta$ contribute at most
\[
       C_{A,\beta}\sum_{d_i\ge\sqrt\delta}
                      d_i(1+i)D(2\sqrt\delta)
                          \lesssim_{A,\beta}D(\delta)
\]
to its $\delta$-neighbourhood, by the inverse norms and determinants.
All remaining charts and the vertical interval cost $O_A(\sqrt\delta)$.
Boundedness and continuity from above give the other scales,
including zero.
\end{proof}

\subsection{An exact rate for sparse binary expansions}

The power bound in Theorem~\ref{reglaw} is sufficient but not
necessary. For example take the mixture with weights $2^{-i}$
of the uniform laws on $[0,2^{-i^2}]$, $i\ge1$. Each satisfies
Proposition~\ref{lawchart} with $\beta=1$, $\kappa=1$ and
$L=2^{i^2}$, by dyadic nesting. The same chart argument works
since $\sum_i2^{-i}(1+i^2)<\infty$, although the mass of
$[0,2^{-i^2}]$ is at least $2^{-i}$.

For other atomless laws the rate can be arbitrarily slow. We
return to the frequency bound of Theorem~\ref{main}.

\begin{cor}\label{cor:freebits}
Let $a_1<a_2<\cdots$ be any infinite sequence of positive integers,
let $\xi_i$ be independent fair bits and let $\mu$ be the law of
$\sum_i 2^{-a_i}\xi_i$. Put
\[
              N(\delta)=\#\{i:2^{-a_i}\ge\delta\}.
\]
One realization $K$ of the exact law satisfies
$|K_\delta|\lesssim(1+N(\delta))^{-1}$ at every $0<\delta\le1/2$.
The reverse inequality holds for every realization. The constants
are absolute.
\end{cor}

\begin{proof}
With $j=N(\delta)$, the first $j$ bits give $2^j$ intervals of
length at most $2\delta$, each of mass $2^{-j}$, with disjoint
interiors. Moving heights to their interval centres changes a
segment by at most $\delta$. Thus $K_\delta$ contains an
equal-frequency realization, giving the lower bound by
Theorem~\ref{main}.

For the upper bound work with $g=\psi$ in \eqref{nu}.
Now $W_v$ denotes exactly the heights with a continuation of
the word $v$ of free bits. Their diameters depend only on $j=|v|$,
and
\[
 D_j=\sum_{i>j}2^{-a_i}\in[2^{-a_{j+1}},2^{1-a_{j+1}}],
 \qquad \operatorname{dist}(W_{v00},W_{v11})\ge D_j/2 .
\]
Indeed the first two bits contribute a separation of $2^{-a_{j+1}}+2^{-a_{j+2}}$, and the remaining tail is
at most $2^{-a_{j+2}}$.

We use the permutation argument of Proposition~\ref{lawchart}
with a deterministic choice of positions. Use fixed constants
$B,C,P,\tau$ from that proof, say for $\beta=1$. At the start
the first $h$ output bits have been paired bijectively with
$h$ input positions among the first $a_h$, initially the first
$h$ positions. Put $m=2h$ and now end at output length $2m$.
Use the same band counts as in Lemma~\ref{digitschedule}, in
decreasing order of $k$, placing one distinguished step at
each successive depth $j=m,m+P,\ldots,2m-P$ until done.

Take $h$ a sufficiently large multiple of $P$.
The windows $[r-B,r+B]$ with
$r=\lfloor-\log_2 D_j\rfloor-k$ are disjoint, lie above $a_h$
and end by $a_{2m}$. Indeed $D_{j+P}\le2^{-P}D_j$ and
$a_{j+1}\ge a_h+j+1-h$.

Reserve all windows in advance. Read a whole window at its
appointed depth and at other steps take the least unused
position outside all reserved windows. At the end exactly $2m$
positions among the first $a_{2m}$ have been read, as required
for the next stage. At any distinguished step, if a position
above its window has already been read, all positions below the
window have been used. Thus parts 2 and 3 of
Lemma~\ref{digitschedule} hold with no exceptions. The same
inversion argument applies on these sets of positions. Unread
input bits need never be used. The output still has the fair
product law.

Take $\eta=2^{-a_{2m+1}}$. At every distinguished step
$\eta/D_j\le 2^{-P}$, more than sufficient for the estimates
following \eqref{eq:wordhit}. A starting output word now fixes
$2^{a_h-h}$ input intervals of length $2^{-a_h}$. In the
integration following \eqref{eq:history} the possible ordinates
for a distinguished $v$ have total length at most
\[
 C_G\,2^{a_h-h}(D_j+|X|2^{-a_h}+\eta)\lesssim_G |X|2^{-h},
\]
since $r-B>a_h$. This is exactly the bound used there. The
candidate counts, the permutation missing all candidates and
the path lengths are unchanged. Thus the closed family of
graphs in this chart can be chosen with $|H_\eta|\lesssim 1/m$
at every stage. As $N(\eta)=2m+1$ at these stages and $h$
quadruples, monotonicity gives $|H_t|\lesssim(1+N(t))^{-1}$.

Finally use \eqref{star} and \eqref{expand}. Writing $j=N(\delta)$,
the charts with $\rho_\gamma\ge2^{-j/2}$ satisfy
$N(3\delta/\rho_\gamma)\ge j/2-3$ since each binary position
occurs at most once. The other charts cost $O(2^{-j/2}+\delta)$
together in a vertical strip. This proves the claim.
\end{proof}

For $a_i=2^i$ the answer is of order
$(1+\log(1+\log(1/\delta)))^{-1}$. At $\delta=2^{-j}$ each
occupied dyadic cell has mass comparable to $1/j$. Thus a
bound based on the largest cell alone would miss the actual rate.

\par\bigskip
\begingroup
\small\raggedright
\setlength{\parindent}{0pt}
\begin{minipage}{\linewidth}
\textit{Hanlin Liu}, Southern University of Science and Technology\par
\textit{Email address}\enspace \href{mailto:liuhl@sustech.edu.cn}{\textsf{liuhl@sustech.edu.cn}}\par
\medskip
\textit{Yilun Chen}, Sun Yat-sen University\par
\textit{Email address}\enspace \href{mailto:chenylun3@mail.sysu.edu.cn}{\textsf{chenylun3@mail.sysu.edu.cn}}\par
\medskip
\textit{Aoqi Zhang}, Sun Yat-sen University\par
\textit{Email address}\enspace \href{mailto:zhangaoq3@mail.sysu.edu.cn}{\textsf{zhangaoq3@mail.sysu.edu.cn}}
\end{minipage}
\par
\endgroup
\end{document}